\newif\ifshowchanges
\showchangesfalse
\documentclass[final,3p,number]{elsarticle}
\usepackage{iftex}
\ifPDFTeX
  \usepackage[utf8]{inputenc}
\fi
\usepackage{placeins,needspace}
\usepackage{lmodern}
\usepackage{amsmath,amssymb,amsthm}
\usepackage{xcolor,tikz,pgfplots}
\pgfplotsset{compat=1.16}
\usetikzlibrary{arrows.meta}
\usepackage[unicode,hidelinks]{hyperref}
\hypersetup{pdftitle={A list packing theorem and a solution to the Faudree--Rousseau--Schelp--Schuster conjecture},
  pdfauthor={Agnieszka G\"orlich and Andrzej \.{Z}ak}}
\journal{Journal of Combinatorial Theory, Series B}
\definecolor{revision}{RGB}{196,0,0}

\DeclareRobustCommand{\chg}[1]{{\changeink #1}}
\newcommand{\byeq}[2]{\mathrel{\overset{\text{\scriptsize\chg{(\ref{#1})}}}{#2}}}
\newcommand{\bytwo}[3]{\mathrel{\overset{\text{\scriptsize\chg{(\ref{#1}),(\ref{#2})}}}{#3}}}
\makeatletter
\newcommand{\newtags}{%
  \let\savedtagform\tagform@
  \def\tagform@##1{\savedtagform{\chg{##1}}}}
\newenvironment{refeq}{\newtags\begin{equation}}{\end{equation}}
\makeatother
\newtheorem{thm}{Theorem}
\newtheorem{cor}[thm]{Corollary}
\newtheorem{lem}[thm]{Lemma}
\theoremstyle{remark}
\newtheorem{rem}[thm]{Remark}
\newcommand{\ind}{\mathbf{1}}
\newcommand{\step}[1]{\par\medskip\noindent\textbf{#1.}\enspace}
\newcommand{\eps}{\varepsilon}
\newcommand{\CC}{\mathcal C}
\newcommand{\GG}{\mathcal G}
\newcommand{\WW}{\mathcal W}
\newcommand{\TT}{\mathcal T}
\newcommand{\SSS}{\mathcal S}
\definecolor{graphink}{HTML}{213447}
\definecolor{chosen}{HTML}{006C69}
\definecolor{omitted}{HTML}{A44820}
\definecolor{guide}{HTML}{AFBBC3}
\tikzset{
  packing/.style={line cap=round,line join=round,font=\small,text=graphink},
  vertex/.style={circle,inner sep=0pt,outer sep=0pt,minimum size=5.1pt,fill=graphink},
  openvertex/.style={vertex,fill=white,draw=graphink,line width=.9pt},
  ordinary/.style={draw=graphink,line width=.85pt},
  selected/.style={draw=chosen,line width=1.6pt},
  excluded/.style={draw=omitted,line width=1.05pt,dash pattern=on 3.2pt off 2.45pt},
  arcD/.style={ordinary,-{Stealth[length=2.25mm,width=1.65mm]},shorten <=1.3pt,shorten >=1.3pt},
  panel/.style={font=\small\bfseries,inner sep=1pt},
  divide/.style={draw=guide,line width=.45pt},
  overpass/.style={preaction={draw=white,line width=4.2pt}},
  box/.style={draw=graphink,line width=.6pt,rounded corners=2pt,align=center,inner sep=4pt,
              text width=33mm,minimum height=13.5mm,font=\footnotesize},
  flowlab/.style={font=\scriptsize,text=chosen,align=center,inner sep=2.5pt},
  region/.style={draw=guide,line width=.7pt,rounded corners=4pt},
  blk/.style={draw=graphink,line width=.6pt,rounded corners=2pt,minimum height=6.4mm,
              minimum width=29mm,inner sep=2pt,font=\footnotesize},
  maps/.style={arcD,draw=chosen,line width=1.15pt}
}
\begin{document}
\begin{frontmatter}
\title{A list packing theorem and a solution to the
Faudree--Rousseau--Schelp--Schuster conjecture\tnoteref{funding}}
\tnotetext[funding]{Research partially supported by the Polish Ministry
of Science and Higher Education.}
\author{Agnieszka G\"orlich}
\author{Andrzej \.{Z}ak}
\affiliation{organization={AGH University of Krakow, Faculty of Applied Mathematics},
  city={Krak\'ow},country={Poland}}
\begin{abstract}
In 1981, Faudree, Rousseau, Schelp and Schuster conjectured that every graph of girth at least five other than a star embeds in its complement. We prove this conjecture for all sufficiently large orders.

We derive this result from a list packing theorem for two graphs of order $m$ and maximum degree $O(\sqrt m)$, only one of which is required to be $C_4$-free. For all sufficiently large $m$, the graphs admit a packing avoiding any prescribed set of $o(m^2)$ forbidden pairs, provided that each vertex belongs to at least $cm$ admissible pairs for some fixed $c>0$.

The proof relies on the weighted version of a deep theorem of Glock, Joos, Kim, K\"uhn and Lichev on conflict-free hypergraph matchings. 
We construct test functions that count configurations of bounded size in a partial packing. The main step is to convert these counts into simultaneous estimates for weighted degrees and codegrees in the residual graph of available pairs. This is achieved by combining the Bonferroni inequalities with exponential weights. A switching argument then completes the packing.
\end{abstract}
\end{frontmatter}
\section{Introduction and main result}
An $n$-vertex graph $G$ embeds in its complement if and only if $K_n$ contains two edge-disjoint copies of $G$. For $n\ge2$, the star $K_{1,n-1}$ admits no such embedding, since its complement contains an isolated vertex.

In 1981, Faudree, Rousseau, Schelp and Schuster~\cite{frss} proved that every $n$-vertex graph of girth at least five other than a star embeds in its complement whenever it has at most $6n/5-2$ edges. They conjectured that the restriction on the number of edges could be omitted.

In 2009, we proved the conjecture under the stronger assumption that the girth is at least six~\cite{gz}. In 2012, under the original girth condition, we established the conjecture for graphs with at most $(2-\varepsilon)n$ edges, for every fixed $\varepsilon>0$ and all sufficiently large $n$~\cite{gz12}. In the present paper we remove the restriction on the number of edges for all sufficiently large $n$.

Our proof uses the notion of \emph{list packing}, introduced by Gy\H{o}ri, Kostochka, McConvey and Yager~\cite{gkmy} as a tool for studying ordinary graph packing. In the main case of the proof, we first prescribe the images of the vertices of large degree. Once $v$ is mapped to $w$, no neighbour of $v$ can be mapped to a neighbour of $w$. Thus the extension of the partial embedding reduces to packing two graphs of maximum degree $O(\sqrt n)$ subject to restrictions on the admissible images of the remaining vertices.

In the terminology of~\cite{gkmy}, a \emph{graph triple} $(G_1,G_2,G_3)$ consists of two graphs $G_1$ and $G_2$ on disjoint vertex sets $V_1$ and $V_2$ of the same size $m$, and a bipartite graph $G_3$ with parts $V_1,V_2$. A \emph{list packing} of the triple is a bijection $f\colon V_1\to V_2$ that maps each edge of $G_1$ to a nonedge of $G_2$ and satisfies $xf(x)\notin E(G_3)$ for every $x\in V_1$. The list of admissible images of $x$ is therefore $V_2\setminus N_{G_3}(x)$.

Our main result allows $G_1$ and $G_2$ to be distinct and requires only one of them to be $C_4$-free.

\begin{thm}\label{main}
Fix $K>0$ and $0<c\le1$. Let $(G_1,G_2,G_3)$ be a graph triple with $|V_1|=|V_2|=m$. Suppose that $G_1$ is $C_4$-free and
\begin{refeq}\label{eq:hyp}
 \max\{\Delta(G_1),\Delta(G_2)\}\le K\sqrt m,\qquad
 \Delta(G_3)\le(1-c)m,\qquad e(G_3)=o(m^2).
\end{refeq}
Then the triple admits a list packing for all sufficiently large $m$.
\end{thm}

\begin{samepage}
Gy\H{o}ri et al.~\cite[Theorem~5]{gkmy} proved that $\Delta(G_1)\Delta(G_2)+\Delta(G_3)<m/2$ suffices for a list packing. Fang and Hou~\cite{fh} obtained a complementary criterion for graphs with only linearly many edges. In Theorem~\ref{main} the product $\Delta(G_1)\Delta(G_2)$ can be an arbitrarily large constant multiple of $m$, and both graphs may have $\Theta(m^{3/2})$ edges. Moreover, a list may contain as few as $\lceil cm\rceil$ images.\par
\end{samepage}

\noindent We deduce the following asymptotic form of the conjecture of Faudree et al.~\cite{frss}.

\begin{cor}\label{application}
For all sufficiently large $n$, the star $K_{1,n-1}$ is the unique $n$-vertex graph of girth at least five that does not embed in its complement.
\end{cor}

\step{Notation}
All graphs are finite and simple. We regard forests as having infinite girth. For a graph $G$ we write $N_G(v)$, $N_G[v]=N_G(v)\cup\{v\}$ and $d_G(v)$ for the neighbourhood, the closed neighbourhood and the degree of $v$. For disjoint sets $U,W\subseteq V(G)$, $E_G(U,W)$ is the set of edges of $G$ with one end in $U$ and the other in $W$, and $e_G(U,W)=|E_G(U,W)|$. For a graph triple we abbreviate $N_i=N_{G_i}$ and $d_i=d_{G_i}$ for $i=1,2$. A bipartite graph with parts $V_1,V_2$ is identified with its edge set, and unless otherwise specified, we write $xy$ with $x\in V_1$ and $y\in V_2$. For a matching $M$, let $V(M)=\bigcup_{e\in M}e$. We write $a=b\pm c$ for $b-c\le a\le b+c$.

\step{Proof outline}
Write $P=K_{V_1,V_2}-G_3$ for the bipartite graph of admissible
pairs. Two pairs $xy$ and $ab$ \emph{conflict} if
$xa\in E(G_1)$ and $yb\in E(G_2)$. We call a matching
\emph{good} if no two of its edges conflict.
Thus, a list packing is precisely a good perfect matching of $P$.

Our proof consists of two main parts. First, we show that a
partial packing satisfying certain conditions can be extended
to a list packing. We then establish the existence of such a
partial packing.

Let $M$ be a good matching in $P$ and let $A$ and $B$ be the
sets of uncovered vertices. The residual graph $Q$ consists of
all pairs in $E_P(A,B)$ that do not conflict with any edge of $M$. Our task is to extend $M$
by finding a good perfect matching in $Q$.

The idea is to choose $M$ so that each uncovered vertex
has relatively few uncovered neighbours in its own graph
and many neighbours in $Q$. We also require
$Q$ to have many edges between any two sufficiently large
sets $I\subseteq A$ and $J\subseteq B$.
Under these conditions Lemma~\ref{lem:completion} extends $M$
by a sequence of switches, each involving three images.

To construct such a matching $M$, we apply a deep theorem
of Glock, Joos, Kim, K\"uhn and Lichev~\cite{gjkkl} on
conflict-free hypergraph matchings to a regular spanning
subgraph $H$ of $P$. This theorem allows us to find a good
matching leaving only a small fraction of the vertices uncovered while simultaneously
controlling a prescribed family of test functions.

The main difficulty lies in designing suitable test functions
and translating the information they provide about $M$ into
the required properties of the graph $Q$. For this purpose,
we introduce weights on the admissible pairs and study the
weighted degrees and codegrees in $Q$. It is at this stage
that we make essential use of the assumption that $G_1$
is $C_4$-free.

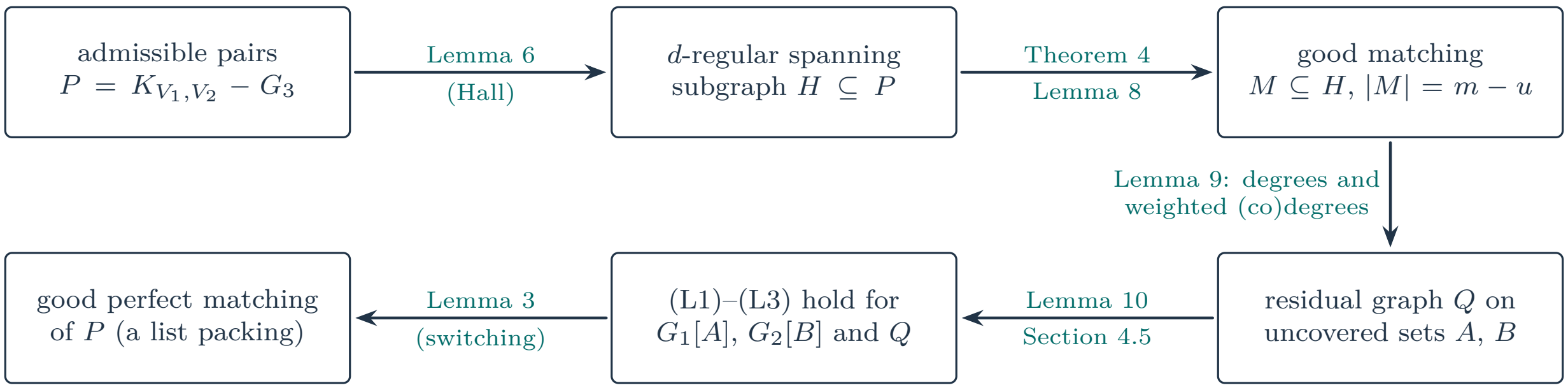
\begin{figure}[!htb]
\centering
\begin{tikzpicture}[packing]
  \node[box] (P) at (0,0) {admissible pairs\\ $P=K_{V_1,V_2}-G_3$};
  \node[box] (H) at (6.3,0) {$d$-regular spanning\\ subgraph $H\subseteq P$};
  \node[box] (M) at (12.6,0) {good matching\\ $M\subseteq H$, $|M|=m-u$};
  \node[box] (Q) at (12.6,-2.55) {residual graph $Q$ on\\ uncovered sets $A$, $B$};
  \node[box] (L) at (6.3,-2.55) {(L1)--(L3) hold for\\ $G_1[A]$, $G_2[B]$ and $Q$};
  \node[box] (F) at (0,-2.55) {good perfect matching\\ of $P$ (a list packing)};
  \draw[arcD] (P)--node[flowlab,above]{Lemma~\ref{lem:regular}}node[flowlab,below]{(Hall)} (H);
  \draw[arcD] (H)--node[flowlab,above]{Theorem~\ref{gj}}node[flowlab,below]{Lemma~\ref{lem:weights}} (M);
  \draw[arcD] (M)--node[flowlab,left]{Lemma~\ref{lem:residual}: degrees and\\ weighted (co)degrees} (Q);
  \draw[arcD] (Q)--node[flowlab,above]{Lemma~\ref{lem:mix}}node[flowlab,below]{Section~\ref{ss:final}} (L);
  \draw[arcD] (L)--node[flowlab,above]{Lemma~\ref{lem:completion}}node[flowlab,below]{(switching)} (F);
\end{tikzpicture}
\caption{The proof of Theorem~\ref{main}. The weighted estimates in Lemma~\ref{lem:residual} give \eqref{lone} and~\eqref{ltwo} via Lemma~\ref{lem:mix}. The residual degree bound~\eqref{degree} gives~\eqref{lthree} by the choice of $\ell$.}
\label{fig:roadmap}
\end{figure}

Figure~\ref{fig:roadmap} summarises the proof of Theorem~\ref{main}. We prove the Completion Lemma in Section~\ref{sec:completion} and state the matching theorem in Section~\ref{sec:gjkkl}. Sections~\ref{sec:partial} and~\ref{sec:application} contain the proofs of Theorem~\ref{main} and Corollary~\ref{application}, respectively.

\FloatBarrier

\section{Extending a partial packing}\label{sec:completion}
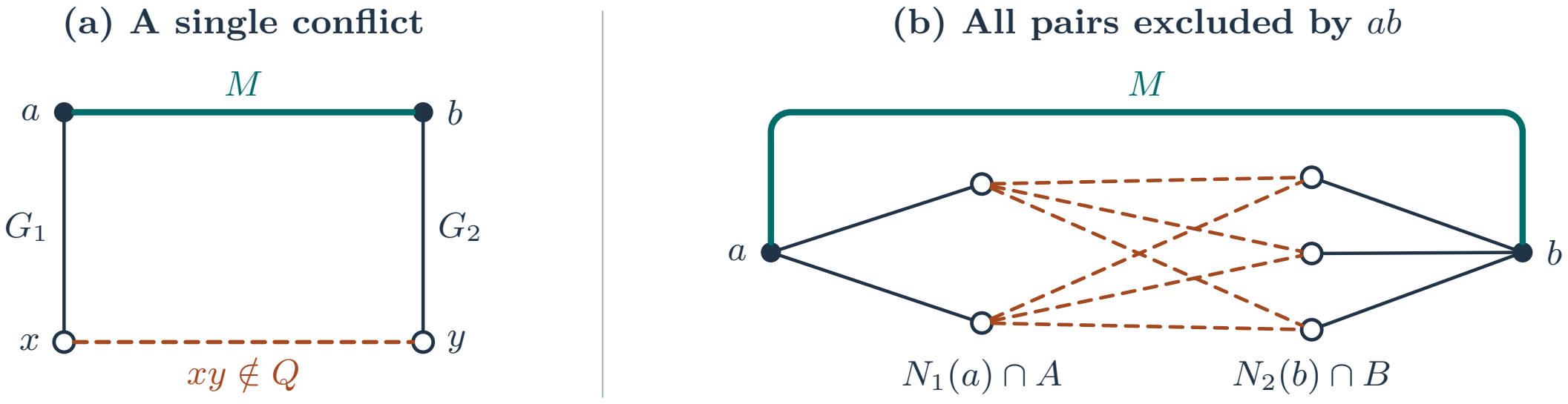
\begin{figure}[!htb]
\centering
\begin{tikzpicture}[packing]
  \node[panel] at (0,1.98) {(a) A single conflict};
  \node[vertex,label=left:$a$] (a) at (-1.6,1.2) {};
  \node[vertex,label=right:$b$] (b) at (1.6,1.2) {};
  \node[openvertex,label=left:$x$] (x) at (-1.6,-.85) {};
  \node[openvertex,label=right:$y$] (y) at (1.6,-.85) {};
  \draw[selected] (a)--node[above,text=chosen] {$M$} (b);
  \draw[ordinary] (a)--node[left] {$G_1$} (x);
  \draw[ordinary] (b)--node[right] {$G_2$} (y);
  \draw[excluded] (x)--node[below,text=omitted] {$xy\notin Q$} (y);
  \draw[divide] (3.2,-1.34)--(3.2,2.1);
  \begin{scope}[xshift=8.05cm]
    \node[panel] at (0,1.98) {(b) All pairs excluded by $ab$};
    \node[vertex,label=left:$a$] (a) at (-3.35,-.05) {};
    \node[vertex,label=right:$b$] (b) at (3.35,-.05) {};
    \draw[selected,rounded corners=5pt] (a)--(-3.35,1.2)--node[above,text=chosen] {$M$} (3.35,1.2)--(b);
    \foreach \i/\pos in {1/.56,2/-.68}{
      \node[openvertex] (x\i) at (-1.47,\pos) {};
      \draw[ordinary] (a)--(x\i);
    }
    \foreach \i/\pos in {1/.62,2/-.06,3/-.74}{
      \node[openvertex] (y\i) at (1.47,\pos) {};
      \draw[ordinary] (b)--(y\i);
      \foreach \k in {1,2}{\draw[excluded,line width=.9pt] (x\k)--(y\i);}
    }
    \node at (-1.47,-1.16) {$N_1(a)\cap A$};
    \node at (1.47,-1.16) {$N_2(b)\cap B$};
  \end{scope}
\end{tikzpicture}
\caption{The effect of fixing $ab\in M$. Open circles denote uncovered vertices. Panel (a) shows the general situation: assigning $x$ to $y$ would map the edge $xa$ of $G_1$ to the edge $yb$ of $G_2$. Panel (b) is an example in which $a$ and $b$ have two and three uncovered neighbours. All six dashed pairs are unavailable, so those present in $P[A,B]$ are absent from $Q$.}
\label{fig:conflict}
\end{figure}

Let $(G_1,G_2,G_3)$ be a graph triple and let $M$ be a good matching in $P$. Put $A=V_1\setminus V(M)$ and $B=V_2\setminus V(M)$. The \emph{residual graph} $Q=Q(M)$ is the bipartite graph with parts $A,B$ whose edges are the pairs $xy\in E_P(A,B)$ that conflict with no edge of $M$ (Figure~\ref{fig:conflict}). Equivalently, for $x\in A$,
\[
 N_Q(x)=(N_P(x)\cap B)\setminus
 \bigcup_{\substack{ab\in M\\a\in N_1(x)}}N_2(b).
\]
Let $M'$ be a perfect matching between $A$ and $B$. Then $M\cup M'$ is a good perfect matching of $P$ if and only if $M'\subseteq E(Q)$ and $M'$ is good. Indeed, membership in $Q$ accounts for all restrictions imposed by $G_3$ and by $M$, and it remains to avoid conflicts inside $M'$. In other words, $M$ extends to a list packing if and only if there is a bijection $f\colon A\to B$ that uses only pairs of $Q$ and packs $G_1[A]$ with $G_2[B]$.

This reduction to a list packing problem on the uncovered
vertices is used by Fang and Hou~\cite{fh} and
\.{Z}ak~\cite[Lemma~6]{zak}. Fang and Hou apply the Lov\'asz
Local Lemma to sparse graphs with a small maximum degree
in the graph of forbidden pairs. \chg{We use the cyclic shift of three images (a $3$-shift) employed by
Kaul, Kostochka and Yu~\cite[Lemma~1 and the proof of Claim~2]{kky}.
Kim and Liu~\cite[Lemma~9.7]{kl} use a similar rotation to complete a partial packing.
Our density conditions are imposed directly on $Q$.} The Completion Lemma imposes no cycle restrictions on $G_A$, $G_B$ or $Q$.

\begin{lem}[Completion Lemma]\label{lem:completion}
Let $G_A,G_B$ be graphs on disjoint sets $A,B$ of size $u$, with maximum degrees $\Delta_A,\Delta_B$, respectively. Let $Q$ be a bipartite graph with parts $A,B$. Suppose that for some $0<\alpha\le1/2$ and $0<\rho\le1$,
\begin{align}
  \delta(Q)&\ge 2\alpha u, \tag{L1}\label{lone}\\
  e_Q(I,J)&\ge\rho |I||J|\quad
     \text{for all } I\subseteq A,\ J\subseteq B \text{ with } |I|,|J|\ge\alpha u, \tag{L2}\label{ltwo}\\
  1+\Delta_A+\Delta_A\Delta_B&<\alpha\rho u. \tag{L3}\label{lthree}
\end{align}
Then there is a bijection $f\colon A\to B$ such that $if(i)\in E(Q)$ for every $i\in A$, and $ii'\in E(G_A)$ implies $f(i)f(i')\notin E(G_B)$.
\end{lem}

\noindent\emph{Idea of the proof.} We take a bijection with as many correctly placed vertices as possible and assume that some vertex $x$ is placed incorrectly. Conditions \eqref{lone} and \eqref{lthree} give many vertices whose image may be handed to $x$, and many vertices that may take the image of $x$. Condition \eqref{ltwo} links the two sets, which yields a cyclic exchange of three images that repairs $x$ and damages nothing.

\begin{proof}
In this proof, pairs $iy$ and $i'y'$ in $A\times B$ \emph{conflict} if $ii'\in E(G_A)$ and $yy'\in E(G_B)$. Let $f\colon A\to B$ be a bijection. We call a pair $iy\in A\times B$ \emph{safe with respect to $f$} if $iy\in E(Q)$ and $iy$ conflicts with no pair $i'f(i')$, $i'\in A$. Equivalently, $iy\in E(Q)$ and $f(N_{G_A}(i))\cap N_{G_B}(y)=\varnothing$. We use two properties of this notion.
\begin{itemize}\setlength{\itemsep}{0pt}
\item[(S1)] Whether $iy$ is safe with respect to $f$ depends only on the restriction of $f$ to $N_{G_A}(i)$.
\item[(S2)] If $iy$ is safe with respect to $f$, then no pair $i'f(i')$ conflicts with $iy$, as conflicts are symmetric.
\end{itemize}
Put $s(f)=|\{i\in A:if(i)\text{ is safe with respect to }f\}|$.
Then $s(f)=u$ if and only if $f$ is a packing of $G_A$ with $G_B$ using only pairs in $Q$.

Choose $f$ maximizing $s(f)$ over all bijections $A\to B$, including those that use pairs outside $Q$. Suppose that $s(f)<u$ and fix $x\in A$ such that $xf(x)$ is not safe. We derive a contradiction in three steps.

\step{Step 1: an auxiliary digraph}
Define a digraph $D$ on $A$ by putting an arc $i\to i'$ if $i'\notin N_{G_A}[i]$ and $if(i')$ is safe with respect to $f$. Thus $i\to i'$ means that $i$ may take the current image of $i'$. The condition $i'\notin N_{G_A}[i]$ ensures that the vertices
of any directed triangle in $D$ form an independent set in $G_A$.
Thus, when we cyclically permute their images in Step~3,
the images of all their neighbours remain unchanged,
preserving the safety of the three new pairs by (S1). The digraph has no loops, and the ends of an arc are nonadjacent in $G_A$. Put $\tau=1+\Delta_A+\Delta_A\Delta_B$. We claim that for every $i\in A$,
\begin{equation}\label{eq:Ddeg}
 d_D^+(i)\ge d_Q(i)-\tau,\qquad d_D^-(i)\ge d_Q(f(i))-\tau.
\end{equation}
For the first bound, each $y\in N_Q(i)$ gives an arc $i\to f^{-1}(y)$ unless
\[
 f^{-1}(y)\in N_{G_A}[i]
 \quad\text{or}\quad
 y\in\bigcup_{a\in N_{G_A}(i)}N_{G_B}(f(a)).
\]
These conditions exclude at most $1+\Delta_A$ and $\Delta_A\Delta_B$ choices, respectively.
For the second bound, put $y=f(i)$. Each $i'\in N_Q(y)$ gives an arc $i'\to i$ unless
\[
 i'\in N_{G_A}[i]
 \quad\text{or}\quad
 i'\in\bigcup_{b\in N_{G_B}(y)}N_{G_A}(f^{-1}(b)).
\]
The same bounds apply. \chg{It follows that}
\begin{refeq}\label{eq:Dmin}
 \min\{\delta^+(D),\delta^-(D)\}
 \byeq{eq:Ddeg}{\ge}\chg{\delta(Q)-\tau}
 \byeq{lone}{\ge}2\alpha u-\tau
 \byeq{lthree}{>}\alpha u.
\end{refeq}

\step{Step 2: a directed triangle through $x$}
Put $I=N_D^+(x)$ and $J=N_D^-(x)$. \chg{By~\eqref{eq:Dmin}, both sets have size at least $\alpha u$.} The number of pairs $(i,i')\in I\times J$ with $if(i')\in E(Q)$ is $e_Q(I,f(J))$. For fixed $i$, at most $\tau$ of these pairs fail to be arcs $i\to i'$, by the argument for the first bound in~\eqref{eq:Ddeg}. The number of arcs from $I$ to $J$ is therefore at least
\[
 e_Q(I,f(J))-\tau|I|
 \byeq{ltwo}{\ge}|I|(\rho|J|-\tau)
 \byeq{eq:Dmin}{\ge}|I|(\rho\alpha u-\tau)
 \byeq{lthree}{>}0.
\]
Choose such an arc $x_1\to x_2$ with $x_1\in I$ and $x_2\in J$. Since $D$ has no loops, the vertices $x,x_1,x_2$ are distinct, even if $I$ and $J$ overlap. They form a directed triangle $x\to x_1\to x_2\to x$ (Figure~\ref{fig:switch}), and they are pairwise nonadjacent in $G_A$.

\begin{figure}[!htb]
\centering
\begin{tikzpicture}[packing]
  \node[panel] at (0,1.96) {(a) Arcs of $D$};
  \node[vertex,label=above:$x$] (x) at (0,1.13) {};
  \node[vertex,label=below:{$x_1\in I$}] (j) at (1.45,-.98) {};
  \node[vertex,label=below:{$x_2\in J$}] (k) at (-1.45,-.98) {};
  \draw[arcD] (x)--(j);
  \draw[arcD,draw=chosen,line width=1.35pt] (j)--(k);
  \draw[arcD] (k)--(x);
  \draw[divide] (2.60,-1.39)--(2.60,2.09);
  \draw[divide] (7.77,-1.39)--(7.77,2.09);
  \foreach \q/\pos in {0/5.15,1/10.32}{
    \begin{scope}[xshift=\pos cm]
      \foreach \v/\lab/\h in {x/x/1.1,j/{x_1}/0,k/{x_2}/-1.1}{
        \node[vertex,label=left:{$\lab$}] (l\v) at (-1.37,\h) {};
        \node[vertex,label=right:{$f(\lab)$}] (r\v) at (1.1,\h) {};
      }
      \ifnum\q=0
        \node[panel] at (0,1.96) {(b) Before the switch};
        \draw[excluded] (lx)--node[above,text=omitted,font=\footnotesize] {unsafe} (rx);
        \draw[ordinary] (lj)--(rj);
        \draw[ordinary] (lk)--(rk);
      \else
        \node[panel] at (0,1.96) {(c) After the switch};
        \draw[selected] (lk)--(rx);
        \draw[selected,overpass] (lx)--(rj);
        \draw[selected,overpass] (lj)--(rk);
        \foreach \v in {lx,lj,rj,rk}{\node[vertex] at (\v) {};}
      \fi
    \end{scope}
  }
\end{tikzpicture}
\caption{The switch in the Completion Lemma (general situation). An arc $i\to i'$ of $D$ means that $i$ may take the image of $i'$. The arc $x_1\to x_2$ from $I$ to $J$ closes the triangle in (a). Panels (b) and (c) show the pairs of $f$ and of $f'$ at $x,x_1,x_2$; all other pairs are unchanged.}
\label{fig:switch}
\end{figure}
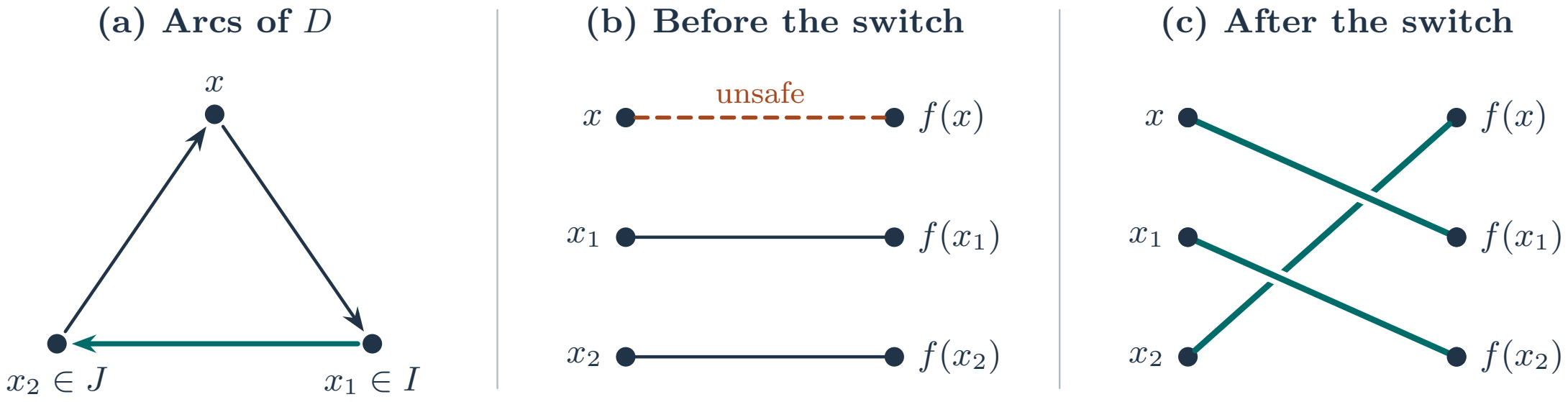

\step{Step 3: the \chg{$3$-shift}}
Define $f'$ to agree with $f$ except that
\[
 f'(x)=f(x_1),\qquad f'(x_1)=f(x_2),\qquad f'(x_2)=f(x).
\]
Put $S=\{x,x_1,x_2\}$. By the definition of $D$, all three new pairs are safe with respect to $f$.

\emph{New pairs.} For every $i\in S$, independence of $S$ in $G_A$ gives
$N_{G_A}(i)\cap S=\varnothing$. Thus $f'=f$ on $N_{G_A}(i)$, so $if'(i)$ remains safe by (S1).

\emph{Unchanged pairs.} If $i\notin S$ and $if(i)$ was safe, it cannot conflict with any unchanged pair. By (S2) it cannot conflict with a new pair either, since each new pair is safe with respect to $f$.

Since $xf(x)$ was unsafe, $s(f')\ge s(f)+1$, a contradiction. Hence $s(f)=u$.
\end{proof}

\section{The conflict-free matching theorem}\label{sec:gjkkl}
We state the weighted theorem of Glock, Joos, Kim, K\"uhn and Lichev~\cite{gjkkl} in the case needed here, in which the underlying hypergraph is a graph and every conflict is a pair of edges. We keep the original labels of the conditions so that they can be compared with the source. Remark~\ref{rem:spec} explains the specialization.

We identify a simple graph $H$ with its edge set and write $|H|=|E(H)|$ and $v(H)=|V(H)|$. A \emph{conflict graph} for $H$ is a graph $\CC$ with vertex set $E(H)$. We write $F_e=N_{\CC}(e)$ for the set of edges in conflict with $e$, and we call a matching in $H$ \emph{$\CC$-free} if it is an independent set of $\CC$. A \emph{test function of order $j\ge1$} is a function $w\colon\binom Hj\to[0,1]$ that vanishes on every set that is not a matching. For $N\subseteq H$ we put
\[
 w(N)=\sum_{T\in\binom Nj}w(T).
\]

\begingroup
\setlength{\abovedisplayskip}{3pt plus 1pt minus 1pt}
\setlength{\belowdisplayskip}{3pt plus 1pt minus 1pt}
\setlength{\jot}{1.2pt}
\Needspace{12\baselineskip}
\begin{thm}[Graph case of {\cite[Theorems~3.1 and~3.3]{gjkkl}}]\label{gj}
There is an $\eps_0>0$ such that for every $0<\eps<\eps_0$ there is a $d_0$ such that the following holds for all integers $d\ge d_0$. Let $\ell\ge2$ be an integer and let $\Gamma\ge1$ and $0<\mu\le1/\ell$ be reals with
\[
 \mu^{-\Gamma\ell}\le d^{\eps^2}.
\]
Let $H$ be a simple graph with $v(H)\le\exp(d^{\eps^2/\ell})$ and $(1-d^{-\eps})d\le\delta(H)\le\Delta(H)\le d$, such that $(1-\mu)v(H)/2$ is an integer. Let $\CC$ be a conflict graph for $H$ satisfying
\begin{align*}
 \Delta(\CC)&\le\Gamma d, &&\tag{C2}\label{gj:C2}\\
 |\{e'\in F_e:v\in e'\}|&\le d^{1-\eps} &&\text{for all } e\in H,\ v\in V(H),\tag{C4}\label{gj:C4}\\
 |F_e\cap F_{e'}|&\le d^{1-\eps} &&\text{for all disjoint } e,e'\in H.\tag{C5}\label{gj:C5}
\end{align*}
Let $\TT$ be a set of at most $\exp(d^{\eps^2/\ell})$ test functions, each of some order $j\in\{1,\ldots,\ell\}$. Assume that every $w\in\TT$, of order $j$ say, satisfies
\begin{align*}
 w(H)&\ge d^{j+\eps}, &&\tag{W1}\label{gj:W1}\\
 \sum_{\substack{T\in\binom Hj\\R\subseteq T}}w(T)&\le\frac{w(H)}{d^{t+\eps}}
 &&\text{for all } 1\le t<j,\ R\in\tbinom Ht,\tag{W2}\label{gj:W2}\\
 |F_e\cap F_{e'}|&\le d^{1-\eps}
 &&\text{if } e,e'\in T,\ e\ne e',\ w(T)>0,\tag{W3}\label{gj:W3}\\
 w(T)&=0 &&\text{if } T\in\tbinom Hj \text{ and } e(\CC[T])>0.\tag{W4}\label{gj:W4}
\end{align*}
Then there is a $\CC$-free matching $M\subseteq H$ of size $(1-\mu)v(H)/2$ such that, for every $w\in\TT$ of order $j$,
\[
 w(M)=(1\pm d^{-\eps/900})\left(\frac{|M|}{|H|}\right)^j w(H).
\]
\end{thm}

\endgroup
\begin{rem}[Specialization and interpretation]\label{rem:spec}
(a) In~\cite[Section~3]{gjkkl} the role of $H$ is played by a $k$-uniform hypergraph, and conflicts are sets of between $2$ and $\ell$ edges. We take $k=2$ and let all conflicts have size two. Then the codegree condition $\Delta_2(H)\le d^{1-\eps}$ of~\cite{gjkkl} holds because $H$ is simple, (C1) holds, and (C3) is vacuous since it concerns conflicts of size at least three. The original \eqref{gj:C2} bounds a sum over conflict sizes and the number of sizes that occur. With one size and $\Gamma\ge1$ it reduces to the condition above.

(b) Condition \eqref{gj:W3} in the published version of~\cite[Section~3]{gjkkl} concerns distinct edges $e$ and $e'$. It bounds the number of sets of $j'$ edges that complete both $e$ and $e'$ to a conflict, for $1\le j'\le\ell-1$. For conflict graphs only $j'=1$ is relevant, and such a set is a common neighbour of $e$ and $e'$ in $\CC$. Two distinct edges that lie in a common set of positive weight are disjoint, because that set is a matching. Hence \eqref{gj:C5} implies \eqref{gj:W3}, and \eqref{gj:W3} is vacuous for tests of order one.

(c) The ratio $|M|/|H|$ is the fraction of edges used by $M$. A random set that contains each edge of $H$ independently with this probability would contain a given $j$-set with probability $(|M|/|H|)^j$. The theorem yields a single matching $M$ for which all test values simultaneously approximate the corresponding expectations to within a relative error of $d^{-\eps/900}$.

(d) The parameter $\ell$ bounds both the size of the conflicts and the order of the tests. Our conflicts are pairs, but we shall use tests of all orders up to $\ell$.
\end{rem}

\section{Proof of Theorem~\ref{main}}\label{sec:partial}
Throughout this section we fix $K>0$ and $0<c\le1$, and we consider a sequence of graph triples satisfying the assumptions of Theorem~\ref{main} with $m\to\infty$. All statements are claimed for sufficiently large $m$. Implicit constants may depend on $K,c,\eta,\ell,\eps$ and, in the Tracking Lemma, on its fixed constants $C_1,C_2$. A term $o(g)$ is bounded in absolute value by $\theta(m)g$, where $\theta(m)\to0$ and $\theta$ does not depend on the vertices, sets or weight functions under consideration.

\subsection{Set-up}\label{ss:setup}

\step{The admissible pairs}
\chg{For $P=K_{V_1,V_2}-G_3$, condition~\eqref{eq:hyp} gives}
\begin{refeq}\label{eq:P}
 \chg{d_P(v)=m-d_{G_3}(v)\ge cm\quad(v\in V_1\cup V_2),}
 \qquad e(P)=m^2-e(G_3)=m^2-o(m^2).
\end{refeq}

\begin{lem}\label{lem:regular}
Put $d=\lfloor cm/4\rfloor$. Then $P$ contains a spanning $d$-regular subgraph $H$.
\end{lem}
\begin{proof}
We remove $d$ perfect matchings from $P$ one after another and let $H$ be their union. It suffices to show that the graph $P'$ obtained from $P$ by removing fewer than $d$ pairwise edge-disjoint perfect matchings has a perfect matching. \chg{By~\eqref{eq:P}, $\delta(P')\ge cm-d\ge 3cm/4$.}

Suppose that $P'$ has no perfect matching. By Hall's theorem there is a set $S\subseteq V_1$ with $|N_{P'}(S)|<|S|$. Put $T=V_2\setminus N_{P'}(S)$, $a=|S|$ and $b=|T|$. Then $a+b>m$, so $a,b>0$. Since $e_{P'}(S,T)=0$,
$a>m-b\ge\delta(P')\ge3cm/4$ and, symmetrically, $b>3cm/4$. The graph $P$ has at least $ab-e(G_3)$ edges between $S$ and $T$, and each removed matching contains at most $\min\{a,b\}$ of them. Consequently
\[
\begin{aligned}
 0=e_{P'}(S,T)&\ge ab-d\min\{a,b\}-e(G_3)\\
   &=\min\{a,b\}\,(\max\{a,b\}-d)-e(G_3)\\
   &\byeq{eq:hyp}{\ge}\frac{3cm}{4}\cdot\frac{cm}{2}-o(m^2),
\end{aligned}
\]
which is false for large $m$.
\end{proof}

\noindent We fix $H$ as in Lemma~\ref{lem:regular}. Thus $|H|=md$ and, for large $m$,
\begin{equation}\label{eq:d}
 cm/5\le d\le cm/4.
\end{equation}

\step{Conflict sets}
For a pair $xy\in V_1\times V_2$ let
\begin{refeq}\label{eq:Fxy}
 F_{xy}=E_H(N_1(x),N_2(y))
\end{refeq}
be the set of edges of $H$ that conflict with $xy$. The conflict graph $\CC$ for $H$ has $N_\CC(e)=F_e$ for $e\in H$, so the good matchings contained in $H$ are exactly the $\CC$-free matchings. The next lemma collects all the estimates on conflict sets that we need. Parts (iii) and (iv) are the only places where the $C_4$-free assumption enters the proof of Theorem~\ref{main}.

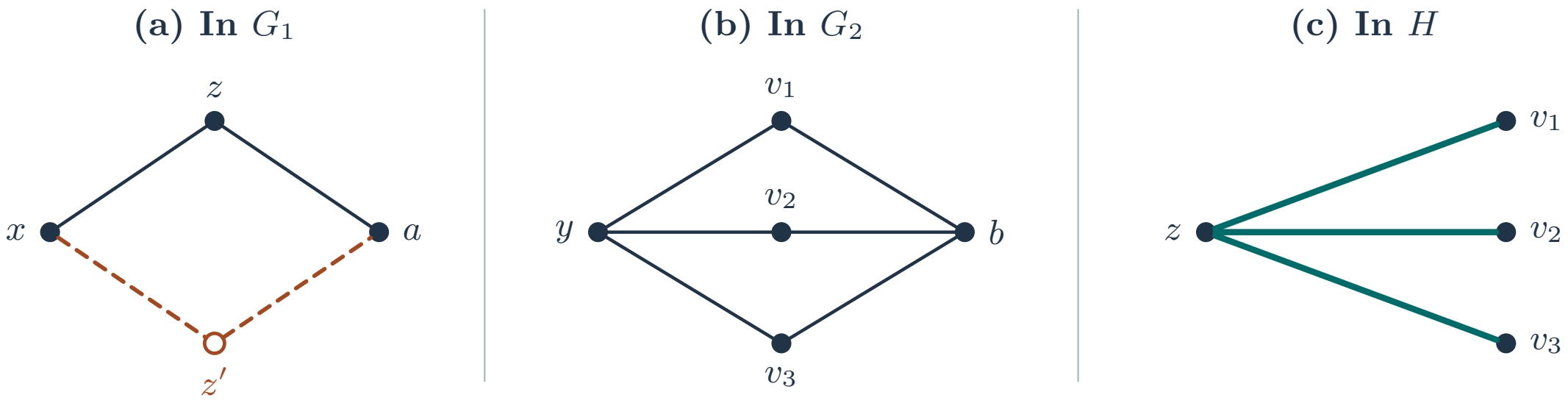
\begin{figure}[!htb]
\centering
\begin{tikzpicture}[packing]
  \node[panel] at (0,1.85) {(a) In $G_1$};
  \node[vertex,label=left:$x$] (x) at (-1.48,0) {};
  \node[vertex,label=right:$a$] (a) at (1.48,0) {};
  \node[vertex,label=above:$z$] (z) at (0,1) {};
  \node[openvertex,draw=omitted,label={[text=omitted]below:$z'$}] (zz) at (0,-1) {};
  \draw[ordinary] (x)--(z)--(a);
  \draw[excluded] (x)--(zz)--(a);
  \draw[divide] (2.43,-1.34)--(2.43,2);
  \begin{scope}[xshift=5.1cm]
    \node[panel] at (0,1.85) {(b) In $G_2$};
    \node[vertex,label=left:$y$] (y) at (-1.65,0) {};
    \node[vertex,label=right:$b$] (b) at (1.65,0) {};
    \foreach \i/\pos/\where in {1/1/above,2/0/above,3/-1/below}{
      \node[vertex,label=\where:{$v_{\i}$}] (v\i) at (0,\pos) {};
      \draw[ordinary] (y)--(v\i)--(b);
    }
  \end{scope}
  \draw[divide] (7.77,-1.34)--(7.77,2);
  \begin{scope}[xshift=10.35cm]
    \node[panel] at (0,1.85) {(c) In $H$};
    \node[vertex,label=left:$z$] (s) at (-1.43,0) {};
    \foreach \i/\pos in {1/1,2/0,3/-1}{
      \node[vertex,label=right:{$v_{\i}$}] (t\i) at (1.27,\pos) {};
      \draw[selected] (s)--(t\i);
    }
  \end{scope}
\end{tikzpicture}
\caption{Lemma~\ref{lem:conf}(iii) in an example with $y\ne b$. (a) A second common neighbour $z'$ of $x$ and $a$ would create the $4$-cycle $x,z,a,z',x$ in $G_1$. (b) The vertices $y$ and $b$ have three common neighbours in $G_2$. (c) Hence $F_{xy}\cap F_{ab}$ consists of those pairs among $zv_1,zv_2,zv_3$ that belong to $H$; the panel shows the case in which all three do.}
\label{fig:star}
\end{figure}

\begin{lem}\label{lem:conf}
Let $xy$ and $ab$ be pairs in $V_1\times V_2$.
\begin{itemize}\setlength{\itemsep}{0pt}
\item[\rm(i)] $|F_{xy}|\le d_1(x)d_2(y)\le K^2m$.
\item[\rm(ii)] Every vertex lies in at most $K\sqrt m$ edges of $F_{xy}$.
\item[\rm(iii)] If $x\ne a$, then $|F_{xy}\cap F_{ab}|\le K\sqrt m$, and all edges of $F_{xy}\cap F_{ab}$ contain the same vertex of $V_1$.
\item[\rm(iv)] In particular, $|F_{xy}\cap F_{x'y}|\le K\sqrt m$ for distinct $x,x'\in V_1$.
\end{itemize}
\end{lem}
\begin{proof}
Parts (i) and (ii) follow from \chg{\eqref{eq:Fxy} and~\eqref{eq:hyp}. Indeed,} an edge of $F_{xy}$ through a vertex of $V_1$ has its other end in $N_2(y)$, and an edge through a vertex of $V_2$ has its other end in $N_1(x)$. For (iii) note that
\[
 F_{xy}\cap F_{ab}=E_H\bigl(N_1(x)\cap N_1(a),\,N_2(y)\cap N_2(b)\bigr).
\]
Since $G_1$ is $C_4$-free, the distinct vertices $x$ and $a$ have at most one common neighbour in $G_1$, while $|N_2(y)\cap N_2(b)|\le K\sqrt m$ (Figure~\ref{fig:star}). Part (iv) is the case $b=y$.
\end{proof}

\FloatBarrier
\step{Parameters}
\chg{Given $K$ and $c$, define the constants in the following order. Set}
\begin{refeq}\label{eq:constants}
 L=\exp(5K^2/c),\qquad \Lambda=10K^2/c,\qquad
 \alpha=\frac{c}{4L},\qquad \rho=\frac1{2L}.
\end{refeq}
\chg{Fix $\eta$ with}
\begin{refeq}\label{eq:eta}
 0<\eta<\frac{\alpha}{16}.
\end{refeq}
Then fix an integer $\ell\ge3$ such that
\begin{equation}\label{eq:ell}
 \frac{K^2}{2\ell}<\frac{\alpha\rho}{2}
 \qquad\text{and}\qquad
 \frac{\Lambda^{r}}{r!}\le\frac{\eta}{2L^2}\quad\text{for } r\in\{\ell-1,\ell\}.
\end{equation}
\chg{Finally, with $\eps_0$ as in Theorem~\ref{gj}, fix}
\begin{refeq}\label{eq:eps}
 0<\eps<\min\{\eps_0,1/2\}.
\end{refeq}
\chg{For each $m$, put}
\begin{refeq}\label{eq:mu}
 u=\lfloor m/(2\ell)\rfloor,\qquad
 \mu=\frac{u}{m}\chg{{}\le\frac1{2\ell}},\qquad
 p=\frac{1-\mu}{d}\chg{{}=\frac{m-u}{md}}.
\end{refeq}
The matching $M$ will have $m-u$ edges and leave $u$ vertices uncovered on each side.
\chg{Thus $p$ is the proportion of edges of $H$ used by $M$.
We record the consequences of~\eqref{eq:d} and~\eqref{eq:mu} that will be used repeatedly.}
\begin{refeq}\label{eq:scale}
 \chg{u=\mu m=\Theta(m),\qquad pd=1-\mu,\qquad p=O(m^{-1}).}
\end{refeq}
\chg{For every pair $xy$, Lemma~\ref{lem:conf}(i) gives}
\begin{equation}\label{eq:pF}
 p|F_{xy}|\le\frac{K^2m}{d}
 \byeq{eq:d}{\le}\frac{5K^2}{c}
 \byeq{eq:constants}{=}\frac\Lambda2.
\end{equation}

\subsection{Tracking weight functions}\label{ss:tracking}
Let $\GG_j$ denote the family of good $j$-edge matchings in $H$. The next lemma is the form in which we use Theorem~\ref{gj}. It requires only upper bounds. Adding $m^{1-j}$ to the weight of each good $j$-edge matching supplies the lower bound \eqref{gj:W1}. This adds $\Theta(m^{j+1})$ in total, but only $O(m^{j-2t+1})=o(m^{j-t+1/2})$ to each sum in~\eqref{a2}.

\begin{lem}[Tracking Lemma]\label{lem:weights}
Let $C_1,C_2>0$ be fixed constants. Let $\WW$ be a family of at most $m^{C_2}$ functions, chosen before the matching $M$ below. Each $w\in\WW$ has an order $j\in\{1,\ldots,\ell\}$ and is a function $w\colon\binom Hj\to[0,\infty)$ that vanishes outside $\GG_j$. As before, $w(N)=\sum_{T\in\binom Nj}w(T)$ for $N\subseteq H$. Suppose that every $w\in\WW$, of order $j$ say, satisfies
\begin{align}
 w(H)&\le C_1m^{j+1},\tag{A1}\label{a1}\\
 \sum_{\substack{T\in\binom Hj\\R\subseteq T}}w(T)
 &\le C_1m^{j-t+1/2}\qquad\text{for all } 1\le t\le j,\ R\in\tbinom Ht.
 \tag{A2}\label{a2}
\end{align}
Then, for all sufficiently large $m$, there is a good matching $M\subseteq H$ of size $m-u$ such that, for every $w\in\WW$ of order $j$,
\begin{equation}\label{test}
 w(M)=p^j w(H)\pm o(m).
\end{equation}
\end{lem}

\noindent For $t=j$ the only set $T$ in~\eqref{a2} is $R$ itself, so~\eqref{a2} includes the pointwise bound $w(T)\le C_1\sqrt m$.

\begin{proof}
\emph{The number of good matchings.} There are $(md)^j$ ordered $j$-tuples of edges of $H$. Each edge of $H$ meets exactly $2d-2$ other edges and conflicts with at most $K^2m$ edges, by Lemma~\ref{lem:conf}(i). For $j\ge2$, the number of ordered $j$-tuples in which some two entries are equal, meet or conflict is therefore at most
\[
 \tbinom j2\, md\,(2d-1+K^2m)\,(md)^{j-2}=O(m^{2j-1}).
\]
All other tuples are orderings of members of $\GG_j$. Hence, for $1\le j\le\ell$,
\begin{equation}\label{eq:Gj}
 |\GG_j|=\frac{(md)^j}{j!}-O(m^{2j-1})=\Theta(m^{2j}).
\end{equation}

\emph{Normalization.} Put $C_0=C_1+1$. For $w\in\WW$ of order $j$ define $\widehat w\colon\binom Hj\to[0,1]$ by
\begin{refeq}\label{eq:normal}
 \widehat w(T)=
 \begin{cases}
 \bigl(w(T)+m^{1-j}\bigr)/(C_0\sqrt m),& T\in\GG_j,\\
 0,&\text{otherwise}.
 \end{cases}
\end{refeq}
\chg{Condition~\eqref{a2} with $t=j$ ensures that $\widehat w$ takes values in $[0,1]$. Moreover,}
\begin{equation}\label{eq:what}
 \widehat w(H)\byeq{eq:normal}{=}\frac{w(H)+m^{1-j}|\GG_j|}{C_0\sqrt m}
 \bytwo{a1}{eq:Gj}{=}\Theta(m^{j+1/2}).
\end{equation}
We apply Theorem~\ref{gj} to $H$, the conflict graph $\CC$ and the normalized tests $\TT=\{\widehat w:w\in\WW\}$, with $\ell$, $\mu$, $\eps$, $d$ as fixed above and $\Gamma=1+5K^2/c$.

\emph{Assumptions on the parameters and on $H$.}
\chg{By~\eqref{eq:d} and~\eqref{eq:mu}, $d\to\infty$ and $\mu\to1/(2\ell)$.
Thus $d\ge d_0$ and $\mu^{-\Gamma\ell}\le d^{\eps^2}$ for large $m$.
The order of $H$ and the number of tests satisfy}
\[
 \max\{v(H),|\TT|\}\le\max\{2m,m^{C_2}\}\le\exp(d^{\eps^2/\ell}).
\]
The graph $H$ is $d$-regular, and $(1-\mu)v(H)/2=m-u$ is an integer.

\emph{Assumptions on $\CC$.} By Lemma~\ref{lem:conf}(i) and~\eqref{eq:d}, $\Delta(\CC)\le K^2m\le(5K^2/c)d\le\Gamma d$, which is \eqref{gj:C2}. By Lemma~\ref{lem:conf}(ii), at most $K\sqrt m$ members of $F_e$ contain a given vertex, and by Lemma~\ref{lem:conf}(iii), $|F_e\cap F_{e'}|\le K\sqrt m$ for disjoint $e,e'\in H$. \chg{By~\eqref{eq:d} and~\eqref{eq:eps},} $K\sqrt m\le d^{1-\eps}$ for large $m$. This gives \eqref{gj:C4} and \eqref{gj:C5}.

\emph{Assumptions on the tests.} Let $w\in\WW$ have order $j$. Condition \eqref{gj:W1} follows \chg{from~\eqref{eq:d}, \eqref{eq:eps} and~\eqref{eq:what}.} For \eqref{gj:W2}, let $1\le t<j$ and $R\in\binom Ht$. At most $(md)^{j-t}\le m^{2(j-t)}$ sets $T\in\GG_j$ contain $R$. \chg{Hence}
\[
 \sum_{T\supseteq R}\widehat w(T)
 \byeq{a2}{\le} \frac{C_1m^{j-t+1/2}+m^{1-j}m^{2(j-t)}}{C_0\sqrt m}
 \le m^{j-t}+m^{j-2t+1/2}\le 2m^{j-t},
\]
while $\widehat w(H)/d^{t+\eps}=\Omega(m^{j-t+1/2-\eps})$ by~\eqref{eq:what}. \chg{This proves \eqref{gj:W2} for large $m$ by~\eqref{eq:eps}.} Condition \eqref{gj:W3} follows from \eqref{gj:C5} by Remark~\ref{rem:spec}(b), and \eqref{gj:W4} holds because $\widehat w$ vanishes outside $\GG_j$.

\emph{Conclusion.} Theorem~\ref{gj} gives a good matching $M\subseteq H$ of size $m-u$. \chg{By~\eqref{eq:mu}, for every} $w\in\WW$ of order $j$,
\[
 \widehat w(M)=(1\pm d^{-\eps/900})\,p^j\,\widehat w(H).
\]
Every $j$-subset of $M$ belongs to $\GG_j$. Multiplying by $C_0\sqrt m$ we obtain
\[
 w(M)+m^{1-j}\tbinom{|M|}{j}=(1\pm d^{-\eps/900})\,p^j\bigl(w(H)+m^{1-j}|\GG_j|\bigr).
\]
\chg{By~\eqref{a1}, \eqref{eq:scale} and~\eqref{eq:Gj},} $p^j\bigl(w(H)+m^{1-j}|\GG_j|\bigr)=O(m)$, so the relative error contributes $o(m)$. \chg{Also, by~\eqref{eq:mu} and~\eqref{eq:Gj},}
\[
 m^{1-j}\Bigl|\tbinom{|M|}{j}-p^j|\GG_j|\Bigr|
 =m^{1-j}\Bigl|\tbinom{|M|}{j}-\frac{|M|^j}{j!}+O(m^{j-1})\Bigr|=O(1).
\]
Subtracting the added term proves~\eqref{test}. All bounds depend on $w$ only through $C_1$, so the error is uniform over $\WW$.
\end{proof}

\subsection{The residual graph}\label{ss:residual}
For a good matching $M\subseteq H$ of size $m-u$, let $A=V_1\setminus V(M)$ and $B=V_2\setminus V(M)$, so that $|A|=|B|=u$. \chg{By Section~\ref{sec:completion} and~\eqref{eq:Fxy},} the residual graph $Q=Q(M)$ has edge set
\begin{refeq}\label{eq:Q}
 E(Q)=\{xy\in E_P(A,B):M\cap F_{xy}=\varnothing\}.
\end{refeq}
Note that $Q$ contains all available pairs of $P$, including those outside $H$.

\step{Weights}
We need to know that $Q$ is dense between any two large sets.
For $x\in A$, the estimates in Steps~6 and~7
below involve the factor $e^{-p|F_{xy}|}$ in the sum over
$y\in N_P(x)$. We compensate for this factor by giving each pair $xy\in P$ the weight
\begin{refeq}\label{eq:omega}
 \omega(xy)=e^{p|F_{xy}|},\qquad
 1\le\omega(xy)\byeq{eq:pF}{\le}\chg{e^{\Lambda/2}}\byeq{eq:constants}{=}L.
\end{refeq}
The weights do not depend on $M$. For a vertex $v\in A\cup B$ and for distinct $x,x'\in A$ we define the weighted degree and the weighted codegree in $Q$ by
\begin{refeq}\label{eq:weighted}
 d_\omega(v)=\sum_{z\in N_Q(v)}\omega(vz),\qquad
 d_\omega(x,x')=\sum_{y\in N_Q(x)\cap N_Q(x')}\omega(xy)\omega(x'y).
\end{refeq}
The next lemma shows that, up to an additive error of $\eta u$, these weighted degrees and codegrees are $\mu$ times the corresponding unweighted quantities in $P$.

\begin{lem}\label{lem:residual}
For all sufficiently large $m$ there is a good matching $M\subseteq H$ of size $m-u$ with the following properties.
\begin{itemize}\setlength{\itemsep}{0pt}
\item[\rm(i)] For $i=1,2$ and every $v\in V_i$, $|N_i(v)\setminus V(M)|=\mu\,d_i(v)\pm o(\sqrt m)$. In particular,
\begin{equation}\label{degree}
 \Delta(G_1[A]),\ \Delta(G_2[B])\le\mu K\sqrt m+o(\sqrt m).
\end{equation}
\item[\rm(ii)] The residual graph $Q=Q(M)$ satisfies
\begin{subequations}\newtags\label{surv}
\begin{align}
 d_\omega(v)&=\mu\,d_P(v)\pm\eta u
 &&\text{for all }v\in A\cup B,\label{eq:degw}\\
 d_\omega(x,x')&=\mu\,|N_P(x)\cap N_P(x')|\pm\eta u
 &&\text{for all distinct }x,x'\in A.\label{eq:codegw}
\end{align}
\end{subequations}
\end{itemize}
\end{lem}

\noindent Codegrees are controlled on the side of $G_1$ only. This suffices for Lemma~\ref{lem:mix}, and it is on this side that the $C_4$-free assumption bounds the overlap of two conflict sets (Lemma~\ref{lem:conf}(iv)).

\begin{proof}
We define a family $\WW$ of weight functions that depends only on the triple, on $H$ and on the fixed parameters. We verify~\eqref{a1} and~\eqref{a2}, apply the Tracking Lemma once, and then read off (i) and (ii) for the resulting matching. Steps 1 to 4 concern arbitrary good matchings $N\subseteq H$ of size $m-u$; the matching $M$ is chosen in Step~5.

\step{Step 1: tests for neighbourhoods}
For $i\in\{1,2\}$ and $v\in V_i$ define the weight function of order one by
$w_v(\{e\})=\sqrt m\cdot\ind_{\{e\cap N_i(v)\ne\varnothing\}}$ for $e\in H$. Every edge of $H$ has exactly one end in $V_i$, so
\begin{refeq}\label{eq:wv}
 w_v(H)=d_i(v)\,d\,\sqrt m\le K\sqrt m\cdot m\cdot\sqrt m=Km^2,
 \qquad
 w_v(\{e\})\le\sqrt m\quad\text{for all } e\in H.
\end{refeq}
These are~\eqref{a1} and~\eqref{a2} for $j=t=1$. If a matching $N$ covers $\kappa$ vertices of $N_i(v)$, then $w_v(N)=\kappa\sqrt m$.

\step{Step 2: from weighted degrees to binomial moments}
Put
\[
 \SSS=\binom{V_1}{1}\cup\binom{V_1}{2}\cup\binom{V_2}{1},
 \qquad |\SSS|=2m+\binom m2.
\]
For $S\in\SSS$ let
\begin{refeq}\label{eq:Y}
 Y(S)=\bigcap_{x\in S}N_P(x)\chg{,\qquad |Y(S)|\le m}
\end{refeq}
be the common neighbourhood of $S$ in $P$.
We use $F_{yx}=F_{xy}$ for $x\in V_1$, $y\in V_2$. For $y\in Y(S)$ put
\begin{refeq}\label{eq:Flambda}
 F(S,y)=\bigcup_{x\in S}F_{xy},\qquad
 \lambda(S,y)=p\sum_{x\in S}|F_{xy}|.
\end{refeq}
Let $N\subseteq H$ be a good matching that leaves $S$ uncovered. \chg{By~\eqref{eq:Q} and~\eqref{eq:Flambda}, a vertex} $y\in Y(S)$ is a common neighbour of $S$ in $Q(N)$ if and only if $N$ does not cover $y$ and $N\cap F(S,y)=\varnothing$. If $S=\{x,x'\}$, then
\[
\begin{aligned}
\omega(xy)\omega(x'y)
&\byeq{eq:omega}{=} e^{p|F_{xy}|}\cdot e^{p|F_{x'y}|}
= e^{p(|F_{xy}|+|F_{x'y}|)}
\byeq{eq:Flambda}{=} e^{\lambda(S,y)}.
\end{aligned}
\]
By~\eqref{eq:pF},
\begin{equation}\label{eq:lambda}
 0\le\lambda(S,y)\le\Lambda\qquad\text{and}\qquad 1\le e^{\lambda(S,y)}\le L^2.
\end{equation}
For a good matching $N\subseteq H$ put
\begin{refeq}\label{eq:dS}
 d_\omega(S;N)=\sum_{y\in Y(S)\setminus V(N)}
 e^{\lambda(S,y)}\,\ind_{\{N\cap F(S,y)=\varnothing\}}.
\end{refeq}
\chg{If $N$ leaves $S$ uncovered, \eqref{eq:weighted} shows that} $d_\omega(S;N)$ is the weighted degree $d_\omega(v)$ in $Q(N)$ for $S=\{v\}$, and the weighted codegree $d_\omega(x,x')$ for $S=\{x,x'\}$.

Fix $y\in Y(S)\setminus V(N)$ and put
$k=|N\cap F(S,y)|$, that is, $k$ is the number of edges
of $N$ that conflict with at least one pair $xy$ with $x\in S$. We say that each such edge \emph{blocks} $y$ for $S$.
By the binomial theorem,
\[
 \ind_{\{k=0\}}
 =\sum_{j=0}^{k}(-1)^j\binom{k}{j}.
\]
Indeed, for $k=0$ the only term is $1$, while for $k>0$
the sum equals $(1-1)^k=0$.

By the Bonferroni inequalities, truncating the above sum
at an odd order gives a lower bound, while truncating it
at an even order gives an upper bound. Thus, for every
odd $r$ and even $r'$ with $0\le r,r'\le\ell-1$, we have
\[
 \sum_{j=0}^{r}(-1)^j
 \binom{|N\cap F(S,y)|}{j}
 \le \ind_{\{N\cap F(S,y)=\varnothing\}}
 \le
 \sum_{j=0}^{r'}(-1)^j
 \binom{|N\cap F(S,y)|}{j},
\]
where we adopt the convention that $\binom{k}{j}=0$
for $j>k$.

For $0\le j\le\ell-1$, put
\begin{refeq}\label{eq:beta}
 \beta_j(S,N):=
 \sum_{y\in Y(S)\setminus V(N)}
 e^{\lambda(S,y)}
 \binom{|N\cap F(S,y)|}{j}.
\end{refeq}

\chg{Multiply the two bounds by $e^{\lambda(S,y)}$, sum over $y\in Y(S)\setminus V(N)$
and interchange the sums. By~\eqref{eq:dS} and~\eqref{eq:beta},}
\begin{equation}\label{eq:bonf}
 \sum_{j=0}^{r}(-1)^j\beta_j(S,N)
 \le d_\omega(S;N)
 \le \sum_{j=0}^{r'}(-1)^j\beta_j(S,N).
\end{equation}

\step{Step 3: binomial moments as tests}

To apply the Tracking Lemma, we need to express
$\beta_j(S,N)$ in terms of weight functions on subsets
of $N$, with the weight of each subset $T$ independent
of the matching $N$ containing it.
The difficulty is that the summation in the definition
of $\beta_j(S,N)$ is restricted to vertices left uncovered
by $N$. To overcome this, we first sum over all vertices
in $Y(S)$ and then subtract the contribution of those
covered by $N$.

Although this subtraction appears to depend on $N$,
it can be achieved by defining a second weight function
independently of $N$. The key idea is to consider all
possible extensions of a good $j$-edge matching in
$F(S,y)$ by an additional edge of $H$ incident with $y$,
provided that the resulting $(j+1)$-edge matching is good.

\medskip
\noindent\emph{The two weight functions.}
Fix $S\in\SSS$ and $0\le j\le\ell-1$.
Put $H(y)=\{h\in H:y\in h\}$. Since no edge of $F(S,y)$ contains $y$,
\begin{refeq}\label{eq:Hy}
 |H(y)|=d,\qquad H(y)\cap F(S,y)=\varnothing.
\end{refeq}

For $T\in\GG_j$, define
\begin{refeq}\label{eq:phi}
 \varphi_{j,S}(T):=
 \sum_{\substack{y\in Y(S)\\T\subseteq F(S,y)}}
 e^{\lambda(S,y)}.
\end{refeq}
Thus $\varphi_{j,S}(T)$ is the total weight of those
vertices $y\in Y(S)$ for which every edge of $T$
blocks $y$.

For $T\in\GG_{j+1}$, define
\begin{refeq}\label{eq:psi}
 \psi_{j+1,S}(T):=
 \sum_{y\in Y(S)}e^{\lambda(S,y)}
 \sum_{h\in T\cap H(y)}
 \ind_{\{T\setminus\{h\}\subseteq F(S,y)\}}.
\end{refeq}
Thus $\psi_{j+1,S}(T)$ is the total weight of those
vertices $y\in Y(S)$ for which one edge of $T$ covers
$y$ and each of the remaining $j$ edges blocks $y$.
Since $T$ is a matching, the edge covering $y$,
if it exists, is unique.

We set both functions equal to zero outside the
corresponding families of good matchings.
Note that both functions are defined independently of $N$.

Recall that, by our convention for weight functions,
for every good matching $N\subseteq H$ we have
\[
 \varphi_{j,S}(N)
 =\sum_{T\in\binom Nj}\varphi_{j,S}(T),
 \qquad
 \psi_{j+1,S}(N)
 =\sum_{T\in\binom N{j+1}}\psi_{j+1,S}(T).
\]
For $j=0$, taking $\GG_0=\{\varnothing\}$, we obtain
\[
 \varphi_{0,S}(N)=\varphi_{0,S}(\varnothing)
 =\sum_{y\in Y(S)}e^{\lambda(S,y)},
\]
a constant independent of $N$.

\medskip
\noindent\textbf{Claim.}
\emph{For every good matching $N\subseteq H$ and every
$0\le j\le\ell-1$, we have}
\begin{equation}\label{eq:identity}
 \beta_j(S,N)
 =\varphi_{j,S}(N)-\psi_{j+1,S}(N).
\end{equation}

\begin{proof}[Proof of the claim]
Since $N$ is a matching, it contains at most one edge
of $H(y)$. Hence
\[
 \ind_{\{y\notin V(N)\}}=1-|N\cap H(y)|.
\]
It follows from \chg{\eqref{eq:beta}} that
\begin{equation}\label{eq:twosums}
\begin{aligned}
 \beta_j(S,N)
 &=
 \sum_{y\in Y(S)}e^{\lambda(S,y)}
 \binom{|N\cap F(S,y)|}{j}\\
 &\quad-
 \sum_{y\in Y(S)}e^{\lambda(S,y)}
 \binom{|N\cap F(S,y)|}{j}|N\cap H(y)|.
\end{aligned}
\end{equation}

We show that the two sums in~\eqref{eq:twosums}
are precisely $\varphi_{j,S}(N)$ and
$\psi_{j+1,S}(N)$, respectively.

For the first sum, interchanging the order of summation
gives
\[
\begin{aligned}
 \varphi_{j,S}(N)
 &\byeq{eq:phi}{=}\sum_{T\in\binom Nj}
   \sum_{\substack{y\in Y(S)\\T\subseteq F(S,y)}}
   e^{\lambda(S,y)}\\
 &=\sum_{y\in Y(S)}e^{\lambda(S,y)}
   \sum_{\substack{T\in\binom Nj\\T\subseteq F(S,y)}}1\\
 &=\sum_{y\in Y(S)}e^{\lambda(S,y)}
   \binom{|N\cap F(S,y)|}{j}.
\end{aligned}
\]

For the second sum, fix $y\in Y(S)$.
The product
\[
 \binom{|N\cap F(S,y)|}{j}|N\cap H(y)|
\]
counts the pairs $(R,h)$ satisfying
\[
 R\in\binom{N\cap F(S,y)}{j},\qquad h\in N\cap H(y).
\]
\chg{By~\eqref{eq:Hy},} the assignment
\[
 (R,h)\longmapsto T=R\cup\{h\}\in\binom{N}{j+1}
\]
maps these pairs onto the sets contributing to $\psi_{j+1,S}(N)$ through $y$.
For fixed $y$ we recover $(R,h)$ from $T$ by
\[
 \{h\}=T\cap H(y),\qquad R=T\setminus\{h\}.
\]
Thus the map is a bijection, and
\[
\begin{aligned}
 \psi_{j+1,S}(N)
 &\byeq{eq:psi}{=}\sum_{T\in\binom N{j+1}}
   \sum_{y\in Y(S)}e^{\lambda(S,y)}
   \sum_{h\in T\cap H(y)}
   \ind_{\{T\setminus\{h\}\subseteq F(S,y)\}}\\
 &=\sum_{y\in Y(S)}e^{\lambda(S,y)}
   \binom{|N\cap F(S,y)|}{j}|N\cap H(y)|.
\end{aligned}
\]
Substituting these two identities into~\eqref{eq:twosums}
proves the claim.
\end{proof}

Figure~\ref{fig:tests} illustrates the two terms
in~\eqref{eq:identity} for $j=2$.

\begin{figure}[!htb]
\centering
\begin{tikzpicture}[packing]
  \draw[divide] (3.85,-1.88)--(3.85,1.69);
  \foreach \q/\pos in {0/0,1/7.7}{
    \begin{scope}[xshift=\pos cm]
      \node[openvertex,label=above:$x$] (x) at (-2.77,.68) {};
      \node[openvertex,label=above:{$x'$}] (xx) at (2.77,.68) {};
      \ifnum\q=0
        \node[panel] at (0,1.55) {(a) $y$ uncovered};
        \node[openvertex,label=above:$y$] (y) at (0,.68) {};
      \else
        \node[panel] at (0,1.55) {(b) $y$ covered by $h$};
        \node[vertex,label=above:$y$] (y) at (0,.68) {};
        \node[vertex,label=below:$z$] (c) at (0,-.7) {};
        \draw[selected] (y)--node[right,pos=.73,text=chosen] {$h$} (c);
      \fi
      \draw[excluded] (x)--(y)--(xx);
      \foreach \i/\sign/\name in {1/-1/x,2/1/xx}{
        \node[vertex,label=below:{$a_{\i}$}] (a\i) at (\sign*2.77,-.7) {};
        \node[vertex,label=below:{$b_{\i}$}] (b\i) at (\sign*1.14,-.7) {};
        \draw[ordinary] (\name)--(a\i);
        \draw[ordinary] (y)--(b\i);
        \draw[selected] (a\i)--(b\i);
      }
      \ifnum\q=0
        \node at (0,-1.61) {$e^{\lambda(S,y)}-0=e^{\lambda(S,y)}$};
      \else
        \node at (0,-1.61) {$e^{\lambda(S,y)}-e^{\lambda(S,y)}=0$};
      \fi
    \end{scope}
  }
\end{tikzpicture}
\caption{The contribution of one vertex $y$ to $\beta_2(S,N)=\varphi_{2,S}(N)-\psi_{3,S}(N)$ in an example with $S=\{x,x'\}$. Thick edges belong to $N$. In both panels $a_1b_1$ conflicts with $xy$ and $a_2b_2$ with $x'y$, and these are the only edges of $N$ in $F(S,y)$. The pair $\{a_1b_1,a_2b_2\}$ contributes $e^{\lambda(S,y)}$ to $\varphi_{2,S}(N)$. Only in (b) does the triple $\{a_1b_1,a_2b_2,h\}$ contribute the same amount to $\psi_{3,S}(N)$. In (a), $y$ is not a common neighbour of $x,x'$ in $Q(N)$, although it contributes to $\beta_2$: its contributions to $\beta_0-\beta_1+\beta_2$ sum to $e^{\lambda(S,y)}(1-2+1)=0$.}
\label{fig:tests}
\end{figure}
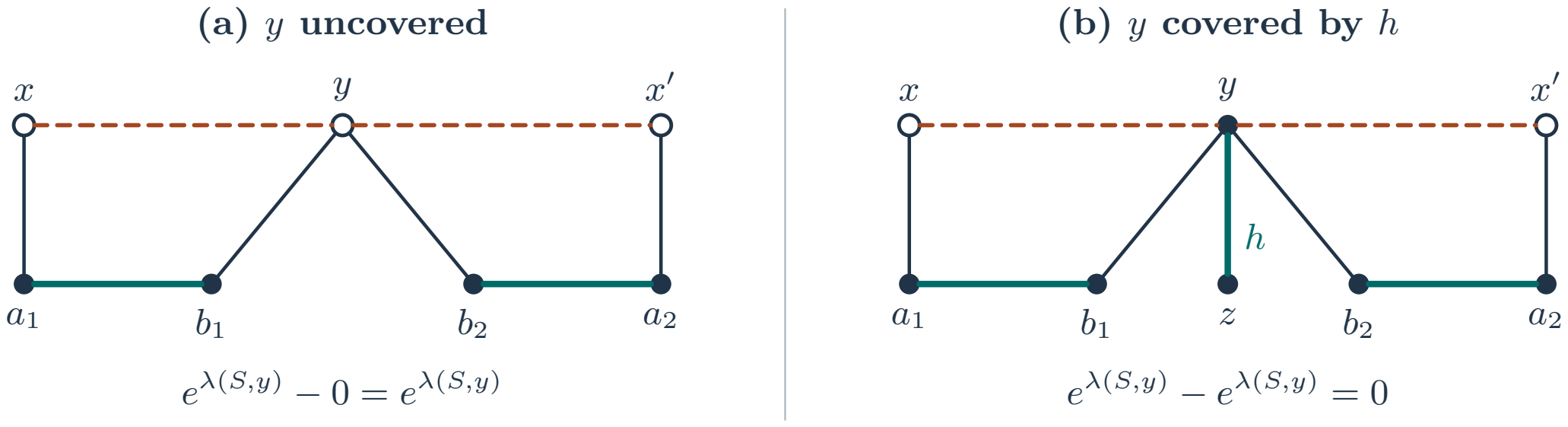

\FloatBarrier
\step{Step 4: verification of \eqref{a1} and \eqref{a2}}
Let $w$ be one of the functions $\varphi_{j,S}$, $\psi_{j,S}$, of order $j\ge1$.
\chg{By~\eqref{eq:phi} and~\eqref{eq:psi}, a set $T\in\GG_j$ receives weight
\emph{through $y$} only if $T\subseteq F(S,y)\cup H(y)$.
As $T$ contains at most one edge through $y$, its contribution through $y$
is at most $e^{\lambda(S,y)}$. Lemma~\ref{lem:conf}(i) gives}
\begin{refeq}\label{eq:pool}
 |F(S,y)\cup H(y)|\byeq{eq:Hy}{=}\chg{|F(S,y)|+d}
 \byeq{eq:Flambda}{\le}2K^2m+d=O(m).
\end{refeq}

\emph{Condition~\eqref{a1}.}
\chg{Summing over the possible $j$-sets for each $y$, we obtain}
\[
\begin{aligned}
 w(H)&\le\chg{\sum_{y\in Y(S)}e^{\lambda(S,y)}\binom{|F(S,y)\cup H(y)|}{j}}\\
 &\bytwo{eq:lambda}{eq:pool}{\le}
 \chg{|Y(S)|}L^2\binom{\lfloor 2K^2m+d\rfloor}{j}
 \byeq{eq:Y}{=}O(m^{j+1}).
\end{aligned}
\]

\emph{Condition~\eqref{a2}.} Let $1\le t\le j$, $R\in\binom Ht$ and $e\in R$. Choose $i$ so that $Y(S)\subseteq V_i$ and let $a$ be the endpoint of $e$ in $V_i$.
If $T\supseteq R$ receives weight through $y$, then
\[
 e\in F(S,y)\cup H(y)\quad\Longrightarrow\quad y\in N_{G_i}[a].
\]
\chg{There are at most $1+d_i(a)\le1+K\sqrt m$ choices for $y$ by~\eqref{eq:hyp}.}
For each such $y$ with $R\subseteq F(S,y)\cup H(y)$, the number of extensions of $R$ to such a set $T$ is at most
\[
 \binom{|F(S,y)\cup H(y)|-t}{j-t}
 \byeq{eq:pool}{\le} \binom{\lfloor 2K^2m+d\rfloor}{j-t}
 =O(m^{j-t}).
\]
\chg{Summing over these choices gives}
\[
 \sum_{\substack{T\in\binom Hj\\R\subseteq T}}w(T)
 \byeq{eq:lambda}{\le}(1+K\sqrt m)L^2
 \chg{\binom{\lfloor 2K^2m+d\rfloor}{j-t}}
 =O(m^{j-t+1/2}).
\]

\step{Step 5: choice of $M$ and proof of (i)}
Take
\[
 \WW=\{w_v:v\in V_1\cup V_2\}
 \cup\{\varphi_{j,S}:S\in\SSS,\ 1\le j<\ell\}
 \cup\{\psi_{j,S}:S\in\SSS,\ 1\le j\le\ell\}.
\]
The constant $\varphi_{0,S}$ requires no test.
The family $\WW$ is independent of $M$ and has size at most $2m+(2\ell-1)|\SSS|=O(m^2)$. By Steps~1 and~4 it satisfies~\eqref{a1} and~\eqref{a2} with a common constant $C_1$. Let $M$ be the good matching given by Lemma~\ref{lem:weights}, and let $A$, $B$ and $Q$ be defined by $M$.

To prove~(i), we first use only the test functions $w_v$.
Let $v\in V_i$ and suppose that $M$ covers $\kappa$
vertices of $N_i(v)$. \chg{Then}
\[
 \kappa\sqrt m=w_v(M)
 \byeq{test}{=}p\,w_v(H)\pm o(m)
 \byeq{eq:wv}{=}p\,d\,d_i(v)\sqrt m\pm o(m).
\]
\chg{Dividing by $\sqrt m$ and subtracting from $d_i(v)$ gives}
\[
 |N_i(v)\setminus V(M)|=d_i(v)-\kappa
 =\chg{(1-pd)d_i(v)\pm o(\sqrt m)}
 \byeq{eq:scale}{=}\mu\,d_i(v)\pm o(\sqrt m).
\]
\chg{Together with~\eqref{eq:hyp}, this proves~\eqref{degree} and completes (i).}

\step{Step 6: evaluating the binomial moments}
Fix $S\in\SSS$ and $0\le j\le\ell-1$. By~\eqref{eq:identity} for $N=M$ and by~\eqref{test}, in which the term of order zero needs no estimate,
\begin{equation}\label{eq:betaM}
 \beta_j(S,M)=p^j\varphi_{j,S}(H)-p^{j+1}\psi_{j+1,S}(H)\pm o(m).
\end{equation}
There are at most two error terms in~\eqref{eq:betaM}, and only one for $j=0$, since each test already includes the sum over $y$. We now compute the two main terms. For $y\in Y(S)$ put $g_j(y)=|\{T\in\GG_j:T\subseteq F(S,y)\}|$. \chg{By~\eqref{eq:phi} and~\eqref{eq:psi},}
\begin{equation}\label{eq:phipsi}
\begin{aligned}
 \varphi_{j,S}(H)&=\sum_{y\in Y(S)}e^{\lambda(S,y)}g_j(y),\\
 \psi_{j+1,S}(H)&=\sum_{y\in Y(S)}e^{\lambda(S,y)}
 \chg{\sum_{\substack{T'\in\GG_j\\T'\subseteq F(S,y)}}
 \bigl|\{h\in H(y):T'\cup\{h\}\in\GG_{j+1}\}\bigr|}.
\end{aligned}
\end{equation}
\chg{We claim that, uniformly in $S$ and $y$,}
\begin{equation}\label{eq:gj}
 p^jg_j(y)=\frac{\lambda(S,y)^j}{j!}\pm O(m^{-1/2})
\end{equation}
\chg{and that for every $T'\in\GG_j$ with $T'\subseteq F(S,y)$,}
\begin{equation}\label{eq:ext}
 \bigl|\{h\in H(y):T'\cup\{h\}\in\GG_{j+1}\}\bigr|=d-O(\sqrt m).
\end{equation}

\emph{Proof of~\eqref{eq:gj}.} Write $F=F(S,y)$. 
If $S=\{x\}$, then $F=F_{xy}$ and hence
\[
 \sum_{z\in S}|F_{zy}|-|F|=0.
\]
If $S=\{x,x'\}$, then
\[
 F=F(S,y)\byeq{eq:Flambda}{=}F_{xy}\cup F_{x'y},
\]
and hence
\[
 |F|=|F_{xy}|+|F_{x'y}|-|F_{xy}\cap F_{x'y}|.
\]
Consequently, by Lemma~\ref{lem:conf}(iv),
\[
 \sum_{z\in S}|F_{zy}|-|F|
 =|F_{xy}\cap F_{x'y}|
 \le K\sqrt m.
\]
Thus, in both cases,
\[
 0\le \lambda(S,y)-p|F|
 \byeq{eq:Flambda}{=}p\left(\sum_{z\in S}|F_{zy}|-|F|\right)
 \le pK\sqrt m\byeq{eq:scale}{=}O(m^{-1/2}),
\]
\chg{or equivalently,}
\begin{equation}\label{eq:pFS}
 p|F|=\lambda(S,y)-O(m^{-1/2}).
\end{equation}
For $j=0$ and $j=1$ we have $g_0(y)=1$ and $g_1(y)=|F|$, so~\eqref{eq:gj} holds. Let $j\ge2$. We bound the number of ordered pairs $(e,e')\in F^2$ such that $e$ and $e'$ are equal, meet or conflict. Each edge of $F$ meets at most $3K\sqrt m$ other edges of $F$. Indeed, at its end on the side of $S$ there are at most $K\sqrt m$ choices for a neighbour of $y$, and at its other end there are at most $|S|K\sqrt m$ choices for a neighbour of a vertex in $S$. Consider $e\in F$ that contains no vertex of $S$. For each $x\in S$, the pairs $e$ and $xy$ have distinct ends in $V_1$ since $e$ avoids $S\cup\{y\}$. Thus $e$ conflicts with at most $K\sqrt m$ edges of $F_{xy}$ by Lemma~\ref{lem:conf}(iii). Hence $e$ conflicts with at most $2K\sqrt m$ edges of $F$. An edge of $F$ can contain a vertex of $S$ only if $|S|=2$; there are at most $2K\sqrt m$ such edges, as their other end lies in $N_2(y)$, and each conflicts with at most \chg{$|F|=O(m)$ edges by~\eqref{eq:pool}.} In total there are $O(m^{3/2})$ such ordered pairs, and so $O(m^{j-1/2})$ ordered $j$-tuples in $F^j$ are not orderings of a good matching. Therefore
\[
 g_j(y)=\frac{|F|^j}{j!}-O(m^{j-1/2}),
\]
\chg{so}
\[
 p^jg_j(y)
 \byeq{eq:scale}{=}\chg{\frac{(p|F|)^j}{j!}\pm O(m^{-1/2})}
 \bytwo{eq:pFS}{eq:lambda}{=}\chg{\frac{\lambda(S,y)^j}{j!}\pm O(m^{-1/2}).}
\]

\emph{Proof of~\eqref{eq:ext}.} For $j=0$ all $d$ edges of $H(y)$ extend the empty matching. Suppose $j\ge1$. Let $e\in T'$. \chg{By~\eqref{eq:Hy}, $e$ meets} at most one edge of $H(y)$. The edges of $H(y)$ that conflict with $e$ are the edges of $F_e$ through $y$, and there are at most $K\sqrt m$ of them by Lemma~\ref{lem:conf}(ii). Hence at most $j(1+K\sqrt m)$ edges $h\in H(y)$ fail.

\chg{Substituting the two estimates into~\eqref{eq:phipsi} gives}
\begin{refeq}\label{eq:twotests}
\begin{aligned}
 p^j\varphi_{j,S}(H)
 &\byeq{eq:gj}{=}\sum_{y\in Y(S)}e^{\lambda(S,y)}\frac{\lambda(S,y)^j}{j!}
   \pm O(\sqrt m),\\
 p^{j+1}\psi_{j+1,S}(H)
 &\byeq{eq:ext}{=}pd\cdot p^j\varphi_{j,S}(H)\pm O(\sqrt m).
\end{aligned}
\end{refeq}
\chg{For the first line the error per $y$ is $O(m^{-1/2})$ by~\eqref{eq:lambda}.
For the second it is $O(p\sqrt m)\,e^{\lambda(S,y)}p^jg_j(y)=O(m^{-1/2})$
by~\eqref{eq:scale}, \eqref{eq:lambda} and~\eqref{eq:gj}.
Summing over $Y(S)$ gives both error bounds by~\eqref{eq:Y}.
Combining~\eqref{eq:betaM} and~\eqref{eq:twotests}, uniformly in $S$ and $j$, we get}
\begin{equation}\label{eq:betafinal}
\begin{aligned}
 \beta_j(S,M)&=\chg{(1-pd)\,p^j\varphi_{j,S}(H)\pm o(m)}\\
 &\bytwo{eq:scale}{eq:twotests}{=}\mu\sum_{y\in Y(S)}e^{\lambda(S,y)}\frac{\lambda(S,y)^j}{j!}\pm o(m).
\end{aligned}
\end{equation}

\begin{figure}[!htb]
\centering
\begin{tikzpicture}
\begin{axis}[
  width=.74\textwidth,height=5.3cm,
  xmin=-.6,xmax=10.6,ymin=-8.8,ymax=8.8,
  xtick={0,1,...,10},ytick={-6,-3,0,1,3,6},
  xlabel={truncation order $r$},
  ylabel={$e^{\lambda}\sum_{j\le r}(-\lambda)^j/j!$},
  label style={font=\small},tick label style={font=\footnotesize},
  axis line style={draw=graphink},tick style={draw=graphink},
  legend style={font=\footnotesize,draw=guide,at={(.98,.95)},anchor=north east},
  legend cell align=left]
  \addplot[draw=guide,line width=.5pt,forget plot] coordinates
    {(0,7.3891) (1,-7.3891) (2,7.3891) (3,-2.4630) (4,2.4630) (5,0.4926)
     (6,1.1494) (7,0.9618) (8,1.0087) (9,0.9982) (10,1.0003)};
  \addplot[draw=chosen,line width=.9pt,forget plot,domain=-.6:10.6,samples=2] {1};
  \addplot[only marks,mark=*,mark size=2pt,color=graphink] coordinates
    {(0,7.3891) (2,7.3891) (4,2.4630) (6,1.1494) (8,1.0087) (10,1.0003)};
  \addlegendentry{$r$ even: upper bound}
  \addplot[only marks,mark=o,mark size=2pt,line width=.9pt,color=omitted] coordinates
    {(1,-7.3891) (3,-2.4630) (5,0.4926) (7,0.9618) (9,0.9982)};
  \addlegendentry{$r$ odd: lower bound}
\end{axis}
\end{tikzpicture}
\caption{The factor multiplying $\mu$ in the bound of Step~7, for the specific value $\lambda(S,y)=2$. The plotted values are $e^{\lambda}\sum_{j=0}^r(-\lambda)^j/j!$. They bound $1$ from above for even $r$ and from below for odd $r$, with error at most $e^\lambda\lambda^{r+1}/(r+1)!$. This is why $\ell$ is chosen after $\Lambda$ and $\eta$ in~\eqref{eq:ell}, and why tests of all orders up to $\ell$ are needed.}
\label{fig:bonferroni}
\end{figure}
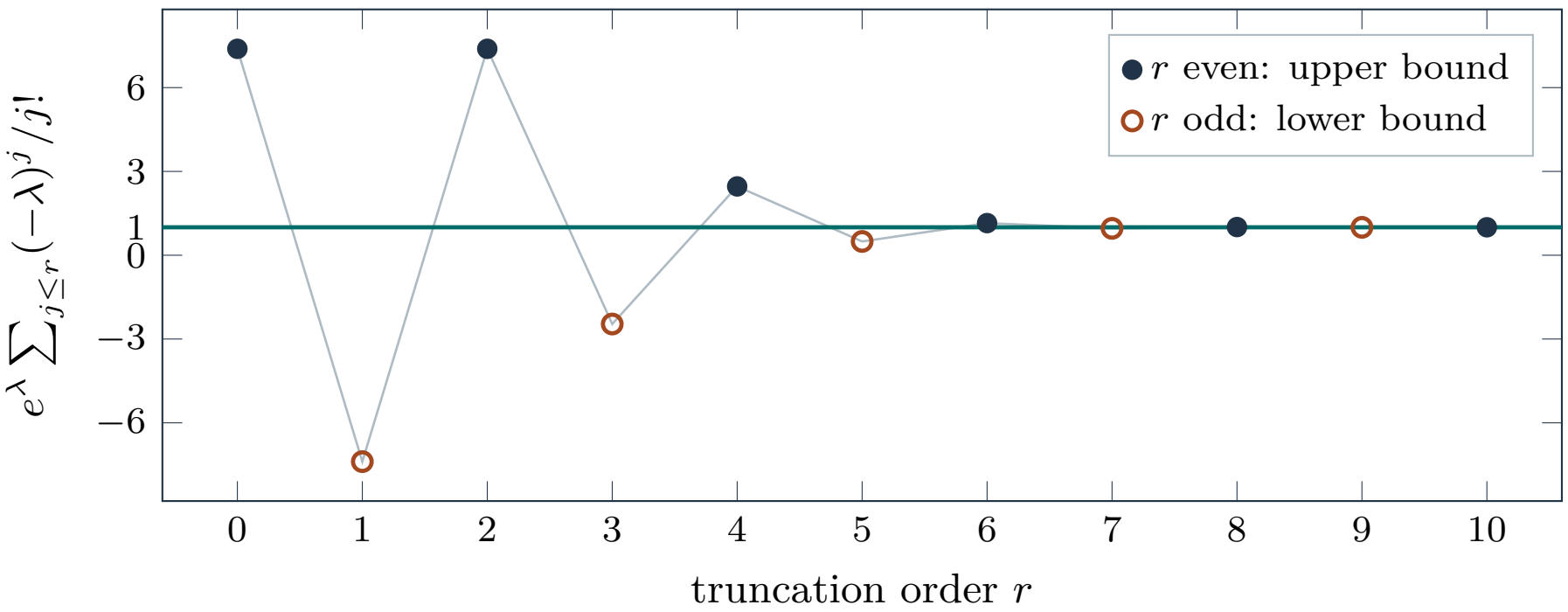

\step{Step 7: proof of (ii)}
Let $S\in\SSS$ with $S\cap V(M)=\varnothing$, so that $d_\omega(S;M)$ is the weighted degree or codegree of $S$ in $Q$. By~\eqref{eq:betafinal}, for $r\in\{\ell-2,\ell-1\}$,
\[
 \sum_{j=0}^{r}(-1)^j\beta_j(S,M)
 =\mu\sum_{y\in Y(S)}e^{\lambda(S,y)}\sum_{j=0}^{r}\frac{(-\lambda(S,y))^j}{j!}\pm o(m).
\]
The inner sum is the degree-$r$ Taylor polynomial of $e^{-z}$ about $0$, evaluated at $\lambda=\lambda(S,y)\in[0,\Lambda]$. All derivatives of $e^{-z}$ have absolute value at most $1$ on this interval. \chg{Taylor's theorem gives}
\[
 \left|e^{-\lambda}-\sum_{j=0}^{r}\frac{(-\lambda)^j}{j!}\right|
 \le \frac{\lambda^{r+1}}{(r+1)!}
 \byeq{eq:lambda}{\le} \frac{\Lambda^{r+1}}{(r+1)!}
 \byeq{eq:ell}{\le} \frac{\eta}{2L^2},\qquad r+1\in\{\ell-1,\ell\}.
\]
\chg{By~\eqref{eq:lambda}, multiplying by $e^{\lambda(S,y)}$ gives
$1\pm\eta/2$ for each summand (Figure~\ref{fig:bonferroni}).
Hence, by~\eqref{eq:scale} and~\eqref{eq:Y},}
\[
 \sum_{j=0}^{r}(-1)^j\beta_j(S,M)=\mu|Y(S)|\pm\tfrac\eta2u\pm o(u)\qquad\text{for } r\in\{\ell-2,\ell-1\}.
\]
One of the two values of $r$ is odd and the other is even.
By the Bonferroni inequalities~\eqref{eq:bonf}, $d_\omega(S;M)=\mu|Y(S)|\pm\eta u$ for large $m$.
\chg{Applying~\eqref{eq:Y} to singletons and to pairs in $A$ gives~\eqref{eq:degw}
and~\eqref{eq:codegw}, respectively.}
\end{proof}

\FloatBarrier
\subsection{Edges between large vertex sets}\label{ss:mix}
From now on $M$ is the matching of Lemma~\ref{lem:residual}, and $A$, $B$, $Q$ are defined by $M$. We convert the information on weighted degrees and codegrees into the assumptions \eqref{lone} and~\eqref{ltwo} of the Completion Lemma. For each large set $I\subseteq A$, the weighted codegrees yield a bound on the mean squared deviation of the weighted degrees into $I$ from $|I|$.

\begin{lem}\label{lem:mix}
\chg{For all sufficiently large $m$ and all $I\subseteq A$, $J\subseteq B$ with
$|I|,|J|\ge\alpha u$,}
\begin{subequations}\newtags\label{mix}
\begin{align}
 \delta(Q)&\ge\frac{c-\eta}{L}\,u,\label{eq:mindegQ}\\
 e_Q(I,J)&\ge\frac{|I||J|}{2L}.\label{eq:edgesQ}
\end{align}
\end{subequations}
\end{lem}
\begin{proof}
For every $v\in A\cup B$, we have
\[
\begin{aligned}
 Ld_Q(v)&=\sum_{y\in N_Q(v)}L
 \byeq{eq:omega}{\ge}\sum_{y\in N_Q(v)}\omega(vy)
 \byeq{eq:weighted}{=}d_\omega(v)\\
 &\byeq{eq:degw}{\ge}\mu d_P(v)-\eta u
 \byeq{eq:P}{\ge}\mu cm-\eta u
 \byeq{eq:scale}{=}(c-\eta)u.
\end{aligned}
\]
\chg{This proves~\eqref{eq:mindegQ}. To prove~\eqref{eq:edgesQ}, fix $I$ and $J$ as in the statement.
For $y\in B$ write}
\begin{refeq}\label{eq:sy}
 s_y=\sum_{x\in N_Q(y)\cap I}\omega(xy).
\end{refeq}

\emph{First moment.} \chg{Double counting the edges between $I$ and $B$ gives}
\begin{refeq}\label{eq:first}
\begin{aligned}
 \sum_{y\in B}s_y
 &=\sum_{x\in I}d_\omega(x)
 \byeq{eq:degw}{\ge}\sum_{x\in I}\bigl(\mu d_P(x)-\eta u\bigr)\\
 &\byeq{eq:P}{=}\chg{\mu\Bigl(m|I|-\sum_{x\in I}d_{G_3}(x)\Bigr)-\eta u|I|}\\
 &\ge\mu\bigl(m|I|-e(G_3)\bigr)-\eta u|I|
 \byeq{eq:scale}{=}(1-\eta)u|I|-\mu\,e(G_3).
\end{aligned}
\end{refeq}
\emph{Second moment.} 
All sums over pairs of vertices below are taken over
ordered pairs. We have
\[
\begin{aligned}
 \sum_{y\in B}s_y^2
 &\byeq{eq:sy}{=}\sum_{y\in B}
   \left(\sum_{x\in N_Q(y)\cap I}\omega(xy)\right)^2\\
 &=\sum_{y\in B}
   \sum_{x,x'\in N_Q(y)\cap I}
   \omega(xy)\omega(x'y)\\
 &=\sum_{y\in B}
   \sum_{\substack{x,x'\in N_Q(y)\cap I\\x\ne x'}}
   \omega(xy)\omega(x'y)
   +\sum_{y\in B}\sum_{x\in N_Q(y)\cap I}\omega(xy)^2\\
 &=\sum_{\substack{x,x'\in I\\x\ne x'}}
   \sum_{y\in N_Q(x)\cap N_Q(x')}
   \omega(xy)\omega(x'y)
   +\sum_{xy\in E_Q(I,B)}\omega(xy)^2\\
 &\byeq{eq:weighted}{=}\sum_{\substack{x,x'\in I\\x\ne x'}}
   d_\omega(x,x')
   +\sum_{xy\in E_Q(I,B)}\omega(xy)^2.
\end{aligned}
\]
\chg{The two sums correspond to distinct and equal indices, respectively. Hence}
\begin{refeq}\label{eq:second}
\begin{aligned}
 \sum_{y\in B}s_y^2
 &\bytwo{eq:codegw}{eq:omega}{\le}\sum_{\substack{x,x'\in I\\x\ne x'}}
   \bigl(\mu|N_P(x)\cap N_P(x')|+\eta u\bigr)
   +L^2e_Q(I,B)\\
 &\le |I|(|I|-1)(\mu m+\eta u)+L^2u|I|\\
 &\byeq{eq:scale}{\le} (1+\eta)u|I|^2+L^2u|I|.
\end{aligned}
\end{refeq}
\emph{Sum of squared deviations.}
\chg{Expanding the square gives}
\begin{refeq}\label{eq:deviation}
\begin{aligned}
 \sum_{y\in B}(s_y-|I|)^2
 &=\sum_{y\in B}s_y^2-2|I|\sum_{y\in B}s_y+u|I|^2\\
 &\bytwo{eq:first}{eq:second}{\le}(1+\eta)u|I|^2+L^2u|I|\\
 &\qquad -2|I|\bigl((1-\eta)u|I|-\mu e(G_3)\bigr)+u|I|^2\\
 &=\bigl(1+\eta-2(1-\eta)+1\bigr)u|I|^2
    +2\mu|I|e(G_3)+L^2u|I|\\
 &=3\eta u|I|^2+2\mu|I|e(G_3)+L^2u|I|.
\end{aligned}
\end{refeq}
\chg{The last two terms are negligible uniformly in $I$, as}
\[
 \frac{2\mu|I|e(G_3)+L^2u|I|}{u|I|^2}
 =\frac{2\mu e(G_3)}{u|I|}+\frac{L^2}{|I|}
 \le\frac{2\mu e(G_3)}{\alpha u^2}+\frac{L^2}{\alpha u}
 \bytwo{eq:hyp}{eq:scale}{=}o(1).
\]
\chg{Thus, for all sufficiently large $m$,}
\begin{refeq}\label{eq:variance}
 \sum_{y\in B}(s_y-|I|)^2
 \byeq{eq:deviation}{\le}3\eta u|I|^2+\eta u|I|^2=4\eta u|I|^2.
\end{refeq}

\emph{Conclusion.}
\chg{Applying the Cauchy--Schwarz inequality on $J$, we obtain}
\begin{refeq}\label{eq:CS}
\begin{aligned}
 \Bigl|\sum_{y\in J}s_y-|I||J|\Bigr|
 &=\Bigl|\sum_{y\in J}(s_y-|I|)\Bigr|
 =\Bigl|\sum_{y\in J}1\cdot(s_y-|I|)\Bigr|\\
 &\le\sqrt{\sum_{y\in J}1^2}\,
      \sqrt{\sum_{y\in J}(s_y-|I|)^2}
 \le\sqrt{|J|}\,\sqrt{\sum_{y\in B}(s_y-|I|)^2}\\
 &\byeq{eq:variance}{\le}\sqrt{|J|}\sqrt{4\eta u|I|^2}
 \le 2\sqrt{\frac{\eta}{\alpha}}\,|I||J|
 \byeq{eq:eta}{<}\frac{|I||J|}{2},
\end{aligned}
\end{refeq}
where the penultimate inequality follows from the assumption on $|J|$. Consequently,
\[
 \frac{|I||J|}{2}
 \byeq{eq:CS}{<}\sum_{y\in J}s_y
 \byeq{eq:sy}{=}\sum_{xy\in E_Q(I,J)}\omega(xy)
 \byeq{eq:omega}{\le}L\,e_Q(I,J).
\]
\chg{Dividing by $L$ proves~\eqref{eq:edgesQ}.}
\end{proof}
\begin{rem}
One might ask whether the second moment argument could be
avoided by using the test functions to control only
\(
  \sum_{y\in B}(s_y-|I|).
\)
In fact, such an estimate already follows from \chg{\eqref{eq:degw}} by double counting. However, positive and negative
deviations may cancel out, so even a small value of
\(
  \left|\sum_{y\in B}(s_y-|I|)\right|
\)
does not guarantee that
\(
  \left|\sum_{y\in J}(s_y-|I|)\right|
\)
is small for every $J\subseteq B$ with $|J|\ge\alpha u$.

Alternatively, one could attempt to introduce separate test
functions for all possible subsets $J\subseteq V_2$.
However, this would require exponentially many test functions,
exceeding the number allowed by Theorem~\ref{gj}.
Moreover, the sets $A$ and $B$ are determined only after
the matching $M$ has been chosen.
\chg{By controlling the weighted codegrees with polynomially many tests,
we obtain~\eqref{eq:variance} for every admissible $I$.
Non-negativity of the summands allows us to restrict the sum}
\chg{to any subset} $J\subseteq B$, and the Cauchy--Schwarz
inequality then gives the desired bound simultaneously for all
sufficiently large sets $I$ and $J$.
\end{rem}

\subsection{Completing the packing}\label{ss:final}
We apply the Completion Lemma (Lemma~\ref{lem:completion}) to $G_A=G_1[A]$, $G_B=G_2[B]$ and $Q$,
\chg{with $\alpha$ and $\rho$ as in~\eqref{eq:constants}.}
From now on only the unweighted graph $Q$ is used.

\emph{Condition~\eqref{lone}.}
\[
 \delta(Q)\byeq{eq:mindegQ}{\ge}\frac{c-\eta}{L}\,u
 \bytwo{eq:constants}{eq:eta}{\ge}\frac{c}{2L}\,u
 \byeq{eq:constants}{=}2\alpha u.
\]

\emph{Condition~\eqref{ltwo}.}
\chg{This follows from~\eqref{eq:edgesQ} and~\eqref{eq:constants}.}

\emph{Condition~\eqref{lthree}.} Write $\Delta_A=\Delta(G_1[A])$ and $\Delta_B=\Delta(G_2[B])$.
\chg{Then}
\[
\begin{aligned}
 1+\Delta_A+\Delta_A\Delta_B
 &\byeq{degree}{\le}\mu^2 K^2m+o(m)
 \byeq{eq:scale}{=}(\mu K^2+o(1))\,u\\
 &\byeq{eq:mu}{\le}\chg{\left(\frac{K^2}{2\ell}+o(1)\right)u}
 \byeq{eq:ell}{<}\alpha\rho u
\end{aligned}
\]
for all sufficiently large $m$.

Lemma~\ref{lem:completion} now gives a bijection $f\colon A\to B$ that uses only pairs of $Q$ and packs $G_1[A]$ with $G_2[B]$. By Section~\ref{sec:completion}, $M\cup\{xf(x):x\in A\}$ is a good perfect matching of $P$, that is, a list packing of $(G_1,G_2,G_3)$. This completes the proof of Theorem~\ref{main}.\hfill$\square$

\section{Application to graphs of girth at least five}\label{sec:application}
Packing two edge-disjoint copies of an $n$-vertex graph $G$ into $K_n$ is equivalent to finding a permutation $\sigma$ of $V(G)$ such that $\sigma(u)\sigma(v)\notin E(G)$ for every $uv\in E(G)$. We call such a permutation a \emph{packing of $G$}. In this section $N(v)$ and $d(v)$ refer to $G$. To allow $5$-cycles, which are excluded in~\cite{gz}, we apply Theorem~\ref{main} to two copies of an induced subgraph of $G$.

\step{Proof of Corollary~\ref{application}}
The star cannot embed in its complement, as noted in the introduction. Let $G$ be an $n$-vertex graph without $C_3$ and $C_4$ that is not a star. We use the following consequences of the girth condition.
\begin{itemize}\setlength{\itemsep}{0pt}
\item[(G1)] $N(v)$ is independent for every $v\in V(G)$.
\item[(G2)] $|N(v)\cap N(w)|\le 1$ for all distinct $v,w\in V(G)$.
\end{itemize}
Choose a vertex $v_0$ of maximum degree $\Delta=\Delta(G)$, and put $U=N(v_0)$ and $W=V(G)\setminus N[v_0]$.
\chg{By (G1), $U$ is independent. By (G2) and the exclusion of the star,}
\begin{refeq}\label{eq:UW}
 n=1+\Delta+|W|,\qquad W\ne\varnothing,\qquad |N(w)\cap U|\le1\quad(w\in W).
\end{refeq}

\begin{figure}[!htb]
\centering
\begin{tikzpicture}[packing]
  \node[panel] at (0,2.5) {(a) The structure of $G$};
  \node[vertex,label=above:$v_0$] (v) at (0,1.8) {};
  \draw[region] (-3.1,.27) rectangle (-.6,.97);
  \draw[region] (.6,.27) rectangle (3.1,.97);
  \draw[region] (-1.25,-1.72) rectangle (3.1,-.86);
  \foreach \i in {1,...,9}{
    \node[vertex] (l\i) at ({-2.95+.275*(\i-1)},.62) {};
    \draw[ordinary] (v)--(l\i);
  }
  \foreach \i/\xx in {1/1.0,2/1.85,3/2.7}{
    \node[vertex] (u\i) at (\xx,.62) {};
    \draw[ordinary] (v)--(u\i);
  }
  \node[vertex,label=below left:$z$] (z) at (-.75,-1.22) {};
  \foreach \i/\xx in {1/.45,2/1.85,3/2.7}{\node[vertex] (w\i) at (\xx,-1.22) {};}
  \draw[ordinary] (u1)--(z);
  \draw[ordinary] (u2)--(w2);
  \draw[ordinary] (u3)--(w3);
  \draw[ordinary] (z)--(w1);
  \node[anchor=north] at (-1.85,.22) {$U_1$};
  \node[anchor=west] at (3.18,.62) {$U\setminus U_1$};
  \node[anchor=west] at (3.18,-1.29) {$W$};
  \draw[divide] (4.9,-2.0)--(4.9,2.65);
  \begin{scope}[xshift=9.2cm]
    \node[panel] at (0,2.5) {(b) The packing $\sigma$};
    \node[blk] (d1) at (-2.3,1.55) {$\{z\}$};
    \node[blk] (i1) at (2.3,1.55) {$\{v_0\}$};
    \node[blk] (d2) at (-2.3,.55) {$N(z)$};
    \node[blk] (i2) at (2.3,.55) {$W$};
    \node[blk] (d3) at (-2.3,-.45) {$R\ni v_0$};
    \node[blk] (i3) at (2.3,-.45) {$U_1$};
    \node[blk] (d4) at (-2.3,-1.45) {$U_1$};
    \node[blk] (i4) at (2.3,-1.45) {unused vertices};
    \draw[maps] (d1)--node[above,font=\scriptsize,text=chosen] {(i)} (i1);
    \draw[maps] (d2)--node[above,font=\scriptsize,text=chosen] {(ii)} (i2);
    \draw[maps] (d3)--node[above,font=\scriptsize,text=chosen] {(iii)} (i3);
    \draw[maps] (d4)--node[above,font=\scriptsize,text=chosen] {(iv)} (i4);
  \end{scope}
\end{tikzpicture}
\caption{Case~1. (a) Here $|U_1|=9$, $|W|=4$ and $\Delta=12=3|W|$. The set $U_1$ consists of the leaves at $v_0$. Each vertex of $U\setminus U_1$ has a neighbour in $W$, and each vertex of $W$ has at most one neighbour in $U$. (b) The four parts of $\sigma$ in general. The maps (ii) and (iii) are injective and (iv) is a bijection. Edges at $z$ are sent to pairs between $v_0$ and $W$. Every other edge has an end in $R$, whose image is a leaf adjacent only to $v_0=\sigma(z)$.}
\label{fig:case1}
\end{figure}
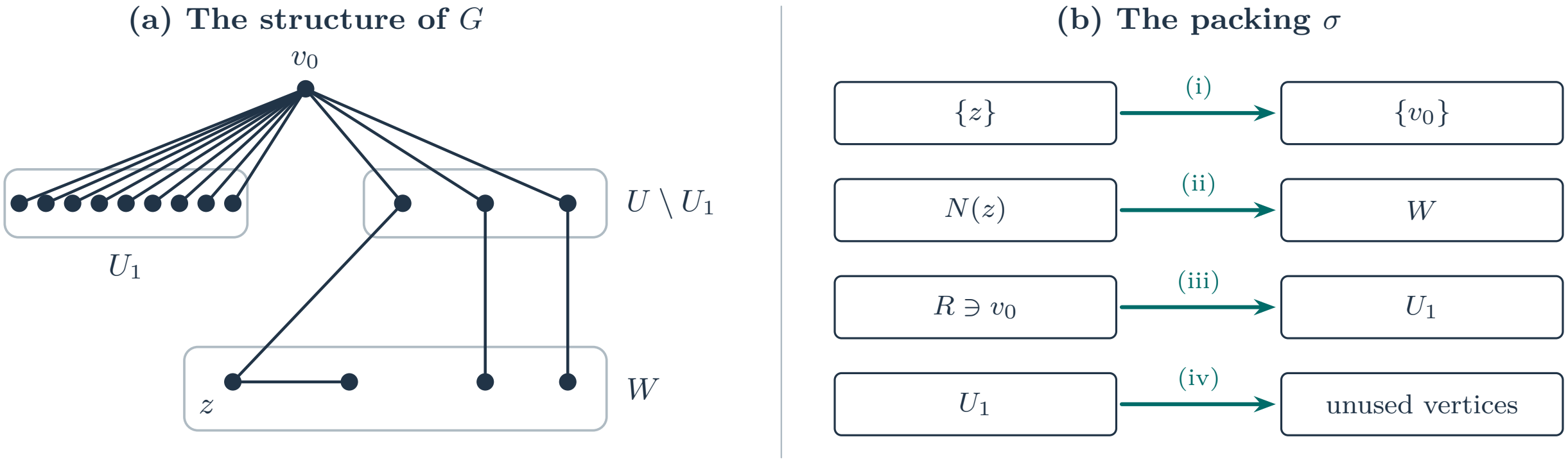

\step{Case 1: $\Delta\ge 3|W|$}
This case needs no assumption on $n$. Let $U_1=\{u\in U:d(u)=1\}$. Since $U$ is independent, each $u\in U\setminus U_1$ has a neighbour in $W$. Thus
\[
 |U\setminus U_1|\le e_G(U,W)=\sum_{w\in W}|N(w)\cap U|\byeq{eq:UW}{\le} |W|,
\]
and hence
\begin{refeq}\label{eq:leaves}
 |U_1|\ge |U|-|W| = \Delta-|W|\ge2|W|.
\end{refeq}
Choose $z\in W$. We define $\sigma$ in four steps (Figure~\ref{fig:case1}).
\begin{itemize}\setlength{\itemsep}{0pt}
\item[(i)] Put $\sigma(z)=v_0$.
\item[(ii)] Map $N(z)$ injectively into $W$. \chg{This is possible by~\eqref{eq:UW}, which gives} $d(z)=|N(z)\cap U|+|N(z)\cap W|\le1+(|W|-1)=|W|$. Note that $N(z)\cap U_1=\varnothing$.
\item[(iii)] Let $R=V(G)\setminus(U_1\cup N[z])$, so that $v_0\in R$. Map $R$ injectively into $U_1$. \chg{Indeed,}
\[
 |R|\le n-|U_1|-1\byeq{eq:UW}{=}\Delta+|W|-|U_1|
 \byeq{eq:leaves}{\le}2|W|\le|U_1|.
\]
\item[(iv)] Map $U_1$ bijectively onto the $|U_1|$ vertices left unused by (i)--(iii).
\end{itemize}
Every edge at $z$ maps to a nonedge since $\sigma(z)=v_0$ and $\sigma(N(z))\subseteq W$. Every other edge $ab$ has an end, say $a$, in $R$. Indeed, $N(z)$ is independent by (G1), and the only neighbour of any vertex in $U_1$ is $v_0\in R$. Thus $\sigma(a)\in U_1$ and $N(\sigma(a))=\{\sigma(z)\}$. Since $b\ne z$, we have $\sigma(a)\sigma(b)\notin E(G)$.

\pagebreak[2]
\step{Case 2: $\Delta<3|W|$}
\chg{Assume now that $n$ is large. By~\eqref{eq:UW}, $n>4\Delta/3$. Thus}
\begin{refeq}\label{eq:X}
 \Delta<3n/4,\qquad X=\{v\in V(G):d(v)>10\sqrt n\}=\{h_1,\ldots,h_r\}.
\end{refeq}
Let $J=\{v_1,\ldots,v_{|J|}\}$ be a nonempty subset of $X$.
By (G2), each $N(v_i)$ has at most one vertex in common
with each of the preceding $i-1$ neighbourhoods.
Thus $N(v_i)$ contributes at least $d(v_i)-(i-1)$
new vertices to their union. Hence
\begin{equation}\label{eq:highdeg}
\begin{aligned}
 n
 \ge\left|\bigcup_{h\in J}N(h)\right|
 \ge\sum_{i=1}^{|J|}\bigl(d(v_i)-(i-1)\bigr)
 =\sum_{h\in J}d(h)-\binom{|J|}{2}
 \byeq{eq:X}{>}10|J|\sqrt n-\binom{|J|}{2}.
\end{aligned}
\end{equation}
If $|J|=\lceil\sqrt n/5\rceil$, then
\[
 n
 \byeq{eq:highdeg}{>}
 10|J|\sqrt n-\binom{|J|}{2}
 \ge 2n-\binom{\lceil\sqrt n/5\rceil}{2}
 >n,
\]
a contradiction. Hence $r<\lceil\sqrt n/5\rceil$.
Applying~\eqref{eq:highdeg} to $J=X$
(the non-strict inequalities being trivially valid
for $X=\varnothing$), we obtain
\begin{equation}\label{eq:sumX}
 r\le\sqrt n/5,\qquad
 \sum_{h\in X}d(h)
 \le n+\binom r2
 \le 2n.
\end{equation}
We proceed in two stages. First we pack the vertices of $X$ by exchanging them with suitable vertices of small degree. Then we pack the remaining vertices by Theorem~\ref{main}, with the first stage encoded in $G_3$.

\Needspace{8\baselineskip}
\step{Stage 1: placing the vertices of large degree}
We claim that there are a set $X'=\{p_1,\ldots,p_r\}\subseteq V(G)\setminus X$ and a packing $g$ of $G[X\cup X']$ with $g(X)=X'$ and $g(X')=X$ such that
\begin{subequations}\newtags\label{eq:partners}
\begin{align}
 |N(v)\cap X'|&\le1\qquad\text{for every }v\in V(G)\setminus X,\label{eq:partnerN}\\
 \sum_{p\in X'}d(p)&\le n/25+10\sqrt n.\label{eq:partnerD}
\end{align}
\end{subequations}
For $r=0$ take $X'=\varnothing$ and let $g$ be the empty map.
\chg{For $r=1$, choose a nonneighbour $p_1\ne h_1$ of $h_1$ by~\eqref{eq:X} and let $g$ exchange them.
Then~\eqref{eq:partnerN} is immediate and~\eqref{eq:partnerD} follows from~\eqref{eq:X}.}

Let $r\ge2$. For $j\in\{1,2\}$ let $C_j$ be the set of candidates for $h_j$, given by
\begin{refeq}\label{eq:candidates}
 C_j=\{p\in N(h_j)\setminus X:N(p)\cap X=\{h_j\},\ d(p)\le\sqrt n/5\}.
\end{refeq}
By (G1) and (G2), the sets
$N(p)\setminus\{h_j\}$, $p\in N(h_j)$,
lie outside $N[h_j]$ and are pairwise disjoint.
Hence
\[
\begin{aligned}
 \sum_{p\in N(h_j)}d(p)
 =d(h_j)+\sum_{p\in N(h_j)}(d(p)-1)
 \le n-1.
\end{aligned}
\]
Consequently, fewer than $5\sqrt n$ neighbours of $h_j$
have degree greater than $\sqrt n/5$.
To obtain $C_j$ from $N(h_j)$, we exclude
\begin{itemize}
 \item at most $r-1$ vertices belonging to $X$,
 \item at most $r-1$ vertices adjacent to a vertex
       of $X\setminus\{h_j\}$, by (G2),
 \item fewer than $5\sqrt n$ vertices of degree
       greater than $\sqrt n/5$.
\end{itemize}
Therefore,
\[
\begin{aligned}
 |C_j|
 >d(h_j)-2(r-1)-5\sqrt n
 \byeq{eq:X}{>}10\sqrt n-2r-5\sqrt n
 \byeq{eq:sumX}{\ge}4\sqrt n.
\end{aligned}
\]

\begin{figure}[!htb]
\centering
\begin{tikzpicture}[packing]
  \node[panel] at (0,1.45) {(a) Edges between $X$ and $X'$};
  \node[panel] at (8.5,1.45) {(b) Their images under $g$};
  \draw[arcD,draw=chosen,line width=1.15pt] (3.28,0)--node[above,text=chosen] {$g$} (5.22,0);
  \foreach \pos/\toplab/\botlab/\sty/\first/\second in {0/h/p/ordinary/1/2,8.5/p/h/excluded/2/1}{
    \begin{scope}[xshift=\pos cm]
      \node[vertex,label=above:{$\toplab_{\first}$}] (s1) at (-1.04,.61) {};
      \node[vertex,label=above:{$\toplab_{\second}$}] (s2) at (2.25,.61) {};
      \foreach \i/\xx in {1/-2.42,3/-1.04,4/.34,2/2.25}{
        \node[vertex,label=below:{$\botlab_{\i}$}] (t\i) at (\xx,-.61) {};
      }
      \foreach \i in {1,3,4}{\draw[\sty] (s1)--(t\i);}
      \draw[\sty] (s2)--(t2);
    \end{scope}
  }
\end{tikzpicture}
\caption{Stage~1 in the example $r=4$. Each vertex in (a) is mapped to the vertex in the same position in (b). The dashed pairs in (b) are nonedges. For example, $h_1p_3$ is mapped to $p_2h_3$, which is a nonedge because $h_2$ is the only neighbour of $p_2$ in $X$.}
\label{fig:permutation}
\end{figure}
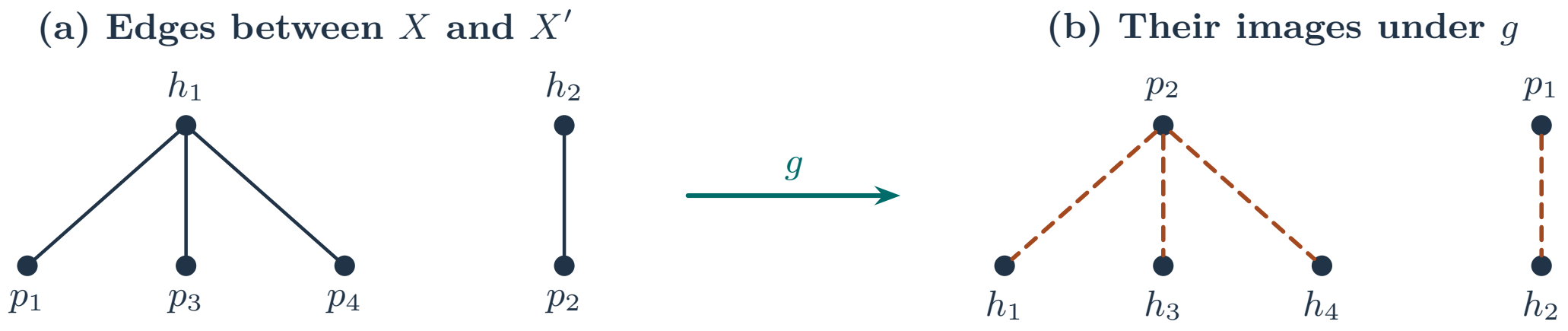

Choose $p_2\in C_2$. Since $h_1\notin N[p_2]$, (G2) gives $|N(v)\cap C_1|\le1$ for every $v\in N[p_2]$. As $p_2\notin C_1$, at most $1+d(p_2)$ vertices of $C_1$ are at distance at most two from $p_2$. Since
\[
 |C_1|-1-d(p_2)\byeq{eq:candidates}{>}4\sqrt n-1-\sqrt n/5\byeq{eq:sumX}{>}r-1,
\]
we can choose distinct $p_1,p_3,\ldots,p_r\in C_1$ at distance at least three from $p_2$. The set $X'=\{p_1,\ldots,p_r\}$ has the following properties.
\begin{itemize}\setlength{\itemsep}{0pt}
\item $X'\cap X=\varnothing$ and $X'$ is independent, since $X'\setminus\{p_2\}\subseteq N(h_1)$ and $N(p_2)\cap X'=\varnothing$.
\item \chg{Property~\eqref{eq:partnerN}} holds. If a vertex $v$ had neighbours $p_i,p_k$ with $i,k\ne2$, then $v=h_1\in X$ by (G2), as $h_1$ is a common neighbour of $p_i$ and $p_k$. A vertex with neighbours $p_2$ and $p_i$, $i\ne2$, would put $p_i$ at distance two from $p_2$.
\item \chg{For~\eqref{eq:partnerD}, we have}
\[
 \sum_{p\in X'}d(p)\byeq{eq:candidates}{\le}r\sqrt n/5
 \byeq{eq:sumX}{\le}n/25.
\]
\item The only edges between $X$ and $X'$ are $h_2p_2$ and $h_1p_i$ for $i\ne2$.
\end{itemize}
\begin{samepage}
Set $g=(h_1\ p_2\ h_2\ p_1)\prod_{i=3}^{r}(h_i\ p_i)$.
Since $X'$ is independent, every edge in $X$ maps to a nonedge. The remaining edges map to nonedges as well (Figure~\ref{fig:permutation}), since
\[
 g(h_2)g(p_2)=p_1h_2\notin E(G),\qquad
 g(h_1)g(p_i)=p_2h_i\notin E(G)\quad(i\ne2).
\]
Thus $g$ is a packing of $G[X\cup X']$.
\end{samepage}

\FloatBarrier
\Needspace{7\baselineskip}
\step{Stage 2: the graph of forbidden pairs}
Let $Z=V(G)\setminus(X\cup X')$ and $m=|Z|$. Take two disjoint copies $G_1,G_2$ of $G[Z]$ and identify each of their vertex sets with $Z$. Write $N_Z(v)=N(v)\cap Z$. The assignment $x\mapsto y$ conflicts with $v\mapsto g(v)$ precisely when $x\in N_Z(v)$ and $y\in N_Z(g(v))$ (Figure~\ref{fig:conflict}). Thus the graph $G_3$ of forbidden pairs has edge set
\begin{refeq}\label{eq:forbidden}
 E(G_3)=\bigcup_{v\in X\cup X'}N_Z(v)\times N_Z(g(v)),
\end{refeq}
where each ordered pair $(x,y)$ represents the edge $xy$ between the two copies of $Z$.

We apply Theorem~\ref{main} with $K=11$ and $c=1/6$.
\begin{refeq}\label{eq:mZ}
 \chg{m=n-2r}\byeq{eq:sumX}{\sim} n.
\end{refeq}

\emph{The graphs $G_1$ and $G_2$.} Both copies of $G[Z]$ are $C_4$-free. \chg{For large $n$,}
\[
 \Delta(G_1)=\Delta(G_2)\byeq{eq:X}{\le}10\sqrt n\byeq{eq:mZ}{\le}11\sqrt m.
\]

\emph{The maximum degree of $G_3$.} For $z\in Z$, put $q=g$ when considering $z$ in the first copy and $q=g^{-1}$ in the second. \chg{In either case, by~\eqref{eq:forbidden},}
\[
 N_{G_3}(z)=\bigcup_{v\in N(z)\cap(X\cup X')}N_Z(q(v)).
\]
\chg{By~\eqref{eq:partnerN}, at most one $v\in X'$ contributes to the union.
The images under $q$ of vertices in $X$ are distinct elements of $X'$. Thus, for large $n$,}
\[
 \Delta(G_3)\le\Delta+\sum_{p\in X'}d(p)
 \bytwo{eq:X}{eq:partnerD}{\le}\frac{3n}4+\frac n{25}+10\sqrt n\byeq{eq:mZ}{\le}\frac{5m}6.
\]

\emph{The number of edges of $G_3$.} \chg{Grouping the terms of~\eqref{eq:forbidden} according to the endpoint in $X$ gives}
\[
\begin{aligned}
 e(G_3)&\le\sum_{v\in X\cup X'}d(v)\,d(g(v))
 =\sum_{h\in X}d(h)\bigl(d(g(h))+d(g^{-1}(h))\bigr)\\
 &\byeq{eq:X}{\le}20\sqrt n\sum_{h\in X}d(h)
 \byeq{eq:sumX}{\le}40\,n^{3/2}\byeq{eq:mZ}{=}o(m^2).
\end{aligned}
\]
Thus, for all sufficiently large $n$, Theorem~\ref{main} gives a list packing $f$ of $(G_1,G_2,G_3)$. The permutation $\sigma=g\cup f$ sends edges within either $X\cup X'$ or $Z$ to nonedges. For $xv\in E_G(Z,X\cup X')$ with $x\in Z$, we have $x\in N_Z(v)$ \chg{and hence, by~\eqref{eq:forbidden},}
\[
 xf(x)\notin E(G_3)\quad\Longrightarrow\quad
 f(x)\notin N_Z(g(v))\quad\Longrightarrow\quad
 \sigma(x)\sigma(v)\notin E(G).
\]
Thus $\sigma$ is a packing of $G$.\hfill$\square$




\section*{Declaration of generative AI and AI-assisted technologies in the manuscript preparation process}

The authors used GPT-6 Astra and GPT-6.3 Astra,
both developed by OpenAI, in the course of this research.

GPT-6 Astra provided an initial proof of the Faudree--Rousseau--Schelp--Schuster conjecture
and suggested the use of the conflict-free matching theorem
of Glock, Joos, Kim, K\"uhn and Lichev to simplify
the probabilistic argument.
Under the authors' direction, GPT-6.3 Astra further
developed this approach, leading to the more general
list packing theorem and its proof presented in this paper.

Both models, together with Claude Opus 5.6, developed by Anthropic,
were also used to assist in drafting and revising
the manuscript and improving its clarity and readability.

The authors directed the investigation, critically
examined and independently verified all mathematical
arguments, revised and expanded the proofs, and
prepared their final exposition.
The authors take full responsibility for the originality,
mathematical correctness and entire content of this work.

\end{document}